\documentclass[10pt]{amsart}
\usepackage{latexsym}
\usepackage{indentfirst}
\usepackage{amssymb,amsfonts,amsmath,amsthm}
\usepackage{graphicx}
\usepackage{mathrsfs}
\usepackage{array}
\usepackage{color}
\usepackage{epstopdf}
\usepackage[all]{xy}
\usepackage{verbatim}
\usepackage{url}
\usepackage{tikz-cd}
\usepackage{relsize}
\usepackage[normalem]{ulem}

\usepackage[linktocpage=true, hidelinks, colorlinks, linkcolor=blue, citecolor=red, bookmarksopen=true, urlcolor=brown]{hyperref}

\usepackage[a4paper,bindingoffset=0.2in,           left=0.5in,right=0.51in,top=0.6in,bottom=0.5in,            footskip=.25in]{geometry}

\usepackage[bbgreekl]{mathbbol}
\DeclareSymbolFontAlphabet{\mathbb}{AMSb} 
\DeclareSymbolFontAlphabet{\mathbbl}{bbold}

\numberwithin{equation}{section}

 \newtheorem{thm}{Theorem}[section]
\newtheorem{theorem}[thm]{Theorem}

\newtheorem{prop}[thm]{Proposition}

\newtheorem{lemma}[thm]{Lemma}
\newtheorem{lem}[thm]{Lemma}

\newtheorem{cor}[thm]{Corollary}

\theoremstyle{definition}

\newtheorem{defn}[thm]{Definition}

\newtheorem{construction}[thm]{Construction}
\newtheorem{notation}[thm]{Notation}

\newtheorem{dfn}[thm]{Definition}
\newtheorem{exam}[thm]{Example}

 \newtheorem{rmk}[thm]{Remark}

\newcommand{\frakp}{{\mathfrak p}}

\newcommand{\frakP}{{\mathfrak P}}

\newcommand{\bB}{{\mathbb B}}
\newcommand{\bC}{{\mathbb C}}
\newcommand{\bD}{{\mathbb D}}

\newcommand{\bG}{{\mathbb G}}

\newcommand{\bN}{{\mathbb N}}

\newcommand{\bV}{{\mathbb V}}
\newcommand{\bW}{{\mathbb W}}

\newcommand{\bZ}{{\mathbb Z}}

\newcommand{\bfB}{{\mathbf B}}

\newcommand{\bfL}{{\mathbf L}}

\newcommand{\bfO}{{\mathbf O}}

\newcommand{\bfV}{{\mathbf V}}

\newcommand{\calD}{{\mathcal D}}
\newcommand{\calE}{{\mathcal E}}

\newcommand{\calM}{{\mathcal M}}

\newcommand{\calO}{{\mathcal O}}

\newcommand{\calX}{{\mathcal X}}

\newcommand{\rD}{{\mathrm D}}
\newcommand{\rd}{{\mathrm d}}

\newcommand{\rH}{{\mathrm H}}

\newcommand{\rR}{{\mathrm R}}

\newcommand{\rT}{{\mathrm T}}

\newcommand{\Zp}{{\bZ_p}}

\newcommand{\BdRp}{{\mathbf{B}_{\mathrm{dR}}^+}}
\newcommand{\BdR}{{\mathbf{B}_{\mathrm{dR}}}}

\newcommand{\BBdRp}{{\bB_{\mathrm{dR}}^+}}           
     
\newcommand{\BBdR}{{\bB_{\mathrm{dR}}}}              

\newcommand{\colim}{{\mathrm{colim}}}       
\newcommand{\Fil}{{\mathrm{Fil}}}           
\newcommand{\Fitt}{{\mathrm{Fitt}}}         
\newcommand{\Gal}{{\mathrm{Gal}}}           
\newcommand{\Gr}{{\mathrm{Gr}}}             
\newcommand{\HIG}{{\mathrm{HIG}}}           
\newcommand{\id}{{\mathrm{id}}}             
\newcommand{\Ker}{{\mathrm{Ker}}}           
\newcommand{\Mat}{{\mathrm{Mat}}}           
\newcommand{\MIC}{{\mathrm{MIC}}}           
\newcommand{\Rep}{{\mathrm{Rep}}}           
\newcommand{\rk}{{\mathrm{rk}}}             
\newcommand{\Spa}{{\mathrm{Spa}}}           
\newcommand{\Tor}{{\mathrm{{Tor}}}}         

\newcommand{\Vect}{{\mathrm{Vect}}}         

\newcommand{\dR}{{\mathrm{dR}}}             
\newcommand{\et}{{\mathrm{\acute{e}t}}}    
\newcommand{\geo}{{\mathrm{geo}}}           
\newcommand{\tor}{{\mathrm{tor}}}           

\begin{document}

\title[]{Strongly Hodge--Tate local systems are de Rham}

\author[]{Hui Gao}
\address{H.G., Department of Mathematics and Shenzhen International Center for Mathematics, Southern University of Science and Technology, Shenzhen 518055, China}   \email{gaoh@sustech.edu.cn}

\author[]{Yupeng Wang}
 \address{Y.W., Shanghai Center for Mathematical Sciences, Fudan University, 2005 Songhu Road, Shanghai, 200438, China.}
 \email{wangyupeng@fudan.edu.cn}

\begin{abstract}
\normalsize{
A theorem of Fontaine says that a $\BdR$-representation of $G_K$ (Galois group of a $p$-adic field $K$) is de Rham, if and only if  the reductions of all its  $G_K$-stable $\BdRp$-lattices are Hodge--Tate $C$-representations. We prove an analogous result for $\BBdRp$-local systems on a quasi-compact smooth rigid analytic variety $X$ over $K$. 
}
\end{abstract}

 
 \date{\today} 
\maketitle
\setcounter{tocdepth}{1}
\tableofcontents 

\section{Introduction}
\subsection{Main results}
Let $K$ be a mixed characteristic complete discrete valuation field with perfect residue field of characteristic $p$. Fix an algebraic closure $\overline{K}$ and denote $G_K=\Gal(\overline{K}/K)$;  let $C$ be the $p$-adic completion of $\overline K$.
In \cite{Fon04}, Fontaine   systematically revisits  theory of Tate \cite{Tat67} and Sen \cite{Sen81} on the category $\Rep_{G_K}(C)$ consisting of $C$-representations (of $G_K$), and then establishes analogous results for $\BdRp$-representations, hence \emph{lifts} results of Sen. In addition, Fontaine  gives a complete \emph{classification} of $C$-representations and $\BdR$-representations. Such classification results lead to the following (quite peculiar) theorem.

\begin{theorem}[\emph{\cite[Prop 3.21]{Fon04}}] \label{thm:intro_fon}
Let $V\in \Rep_{G_K}(\BdRp)$. Then $V$ is de Rham  if and only if for any $G_K$-stable $\BdRp$-sub-lattice $W$, the $C$-representation $\overline W:=W/tW$ is Hodge--Tate.
\end{theorem}
Here recall $V$ is called de Rham if the $\BdR$-representation $V[1/t]$ is (semi-linearly) trivial; a $\BdRp$-sub-lattice is a $\BdRp$-sub-module $W$ such that $W[1/t]=V[1/t]$; $\overline W:=W/tW$ is called Hodge--Tate if the $C[t^{\pm 1}]$-representation $\overline W\otimes_CC[t^{\pm 1}]$ is (semi-linearly) trivial.
Note that \cite[Prop 3.21]{Fon04} is stated for a $\BdR$-representation; the current equivalent form as stated in Theorem \ref{thm:intro_fon} is convenient for comparison with our relative version (because in the relative case, a $\BBdR$-local system might not admit a $\BBdRp$-lattice).

Theorem \ref{thm:intro_fon} is quite surprising, since it seems that passing from a  $\BdRp$-representation to a $C$-representation loses quite a lot of information. In addition, Fontaine's proof relies on his \emph{classification theorems}, making it difficult to understand the theorem in a more \emph{conceptual} way. 

Recently, there have been many interesting (and sometimes  surprising) progress concerning relative version of the $\BdRp$-representations, i.e., the $\BBdRp$-local systems on smooth rigid analytic varieties, particularly in the context of $p$-adic Riemann--Hilbert correspondence (and the relative version of Fontaine--Mazur conjecture).
One particular theme of these results focus on \emph{de Rhamness (resp. Hodge--Tateness) criterion} of a local system; cf.~ \cite{LZ17,Shi18,Pet23} etc.
The goal of this paper is to provide yet another de Rhamness criterion generalizing Theorem \ref{thm:intro_fon}. We first make the following definition.

\begin{defn}[Definition \ref{dfn:sHT}]
    Let $X$ be a smooth rigid analytic variety over $K$ and let $\bV \in \Vect(X_v, \bB_{\dR}^+)$ be a $\bB_{\dR}^+$-local system. We say $\bV$ is \emph{strongly Hodge--Tate} if for any lattice $\bW\subset \bV$, the induced $v$-bundle $\overline \bW:=\bW/t\bW \in \Vect(X_v,\widehat \calO_X)$ is Hodge--Tate (cf. Definition \ref{dfn:dR-LZ}(2)). Here, by a lattice $\bW\subset\bV$, we mean a sub-$\bB_{\dR}^+$-local system $\bW$ such that $\bW[\frac1t] = \bV[\frac1t]$ (cf. Definition \ref{dfn:lattice}).
\end{defn}

\begin{thm}[Theorem \ref{thm:sHT is dR-LZ}] \label{thm:intro_main}
    Suppose that $X$ is quasi-compact smooth rigid analytic variety over $K$. For any $\bV \in \Vect(X_v, \bB_{\dR}^+)$, it is de Rham if and only if it is strongly Hodge--Tate. 
\end{thm}
    
\begin{rmk}\label{rmk:main-pitfall}
    Let us explain some natural pitfalls on possible strategies to prove Theorem \ref{thm:intro_main}.
    \begin{enumerate}
        \item As mentioned above, Fontaine proved Theorem \ref{thm:intro_fon} by classifying all $\bfB_{\dR}$-representations of $G_K$. For this purpose, he considered the representations of a certain algebraic group \cite{Fon04}. However, this method seems difficult to generalize to the relative case. In particular, there is no such a classification of $\bB_{\dR}^+$-local systems for general smooth rigid analytic varieties.

        \item By \cite{LZ17}, for a $\bB_{\dR}^+$-local system $\bV$ (and suppose $X$ is geometrically connected), one can check the de Rhamness at one classical point $x\in X$; that is, $\bV$ is de Rham if and only if $\bV_x$ is de Rham as a $\bfB_{\dR}^+$-representation of $G_{\kappa(x)}$, where $\kappa(x)$ denotes the residue field of $x$ and is a finite extension of $K$. So Theorem \ref{thm:intro_fon} warrants that it suffices to consider sub-$\bfB_{\dR}^+$-lattices of $V:=\bV_x$. However, the problem is that a lattice $W$ of $V$ may \emph{not} be of the form $W = \bW_x$ for a lattice $\bW\subset\bV$ (that is: $W$ might not \emph{globalize}). 
        In particular, Theorem \ref{thm:intro_main} is not an immediate consequence of Theorem \ref{thm:intro_fon}.

        \item Note that for a $\bB_{\dR}^+$-local system (resp. $v$-bundle) $\bV$, it being de Rham (resp. Hodge--Tate) is a local problem on $X_\et$. However, one can not reduce Theorem \ref{thm:intro_main} to the affinoid case at the beginning for a similar reason: For an \'etale localization $U\to X$, a lattice of the restriction $\bV_{\mid_U}$ does \emph{not} necessarily globalize to a global lattice of $\bV$.
    \end{enumerate}
\end{rmk}

\subsection{Sen theory and revisit to Theorem \ref{thm:intro_fon}}
  To overcome the above problem, we need a more intrinsic criterion for a $\bB_{\dR}^+$-local system being de Rham or (strongly) Hodge--Tate, which is well-known as the Sen theory nowadays.

  We first deal with the one-point case; that is, $X = \Spa(K,\calO_K)$. This, in particular, gives a new proof of Theorem \ref{thm:intro_fon}.
  Let $K_\infty/K$ be the $p$-adic cyclotomic extension with Galois group $\Gamma_K:=\Gal(K_\infty/K)$. Denote by $\chi:\Gamma_K\to\bZ_p^\times$ be the $p$-adic cyclotomic character. 
  \begin{thm}[\emph{\cite{Sen81}}]\label{thm:intro Sen-HT}
    Let $\widehat K_\infty$ be the $p$-adic completion of $K_\infty$, which is exactly $C^{G_{K_\infty}}$.
      \begin{enumerate}
          \item There exist equivalences of categories
          \[\Rep_{G_K}(C)\simeq \Rep_{\Gamma_K}(\widehat K_\infty)\simeq \Rep_{\Gamma_K}(K_\infty)\]
          that is compatible with taking tensor products, duals, and cohomologies. Here, from the left to the right, the first equivalence is given by taking $G_{K_\infty}$-invariant $V\mapsto V^{G_{K_\infty}}$while the second equivalence is given by taking $\Gamma_K$-locally analytic vectors; the functors from the right to the left are always induced by scalar extension.

          \item For any $V\in \Rep_{G_K}(C)$ with the associated $\rD_{\rm Sen}(V)\in \Rep_{\Gamma_K}(K_\infty)$, define 
          \[\phi_V:=\lim_{\gamma\in \Gamma_K,\gamma\to 1}\frac{\log\gamma}{\log\chi(\gamma)}:\rD_{\rm Sen}(V)\to \rD_{\rm Sen}(V).\] 
          Then $\phi_V$ is a $\Gamma_K$-equivariant $K_\infty$-linear operator such that there exists a natural quasi-isomorphism
          \[\rR\Gamma(G_K,V)\otimes_KK_\infty\to \rR\Gamma(\rD_{\rm Sen}(V),\phi_V):=[\rD_{\rm Sen}(V)\xrightarrow{\phi_V}\rD_{\rm Sen}(V)].\]
      \end{enumerate}
  \end{thm}
  Similarly, for $\bfB_{\dR}^+$-representations, we have the following result.
  \begin{thm}[\emph{\cite{Fon04}}]\label{thm:intro Sen-dR}
    Let $\bfL_{\dR}^+:= (\bfB_{\dR}^+)^{G_{K_\infty}}$ and $\widehat \bfO_{K_\infty}:=K_\infty[[t]]$.
      \begin{enumerate}
          \item There exist equivalences of categories
          \[\Rep_{G_K}(\bfB_{\dR}^+)\simeq \Rep_{\Gamma_K}(\bfL_{\dR}^+)\simeq \Rep_{\Gamma_K}(\widehat \bfO_{K_\infty})\]
          that is compatible with taking tensor products, duals, and cohomologies. Here, from the left to the right, the first equivalence is given by taking $G_{K_\infty}$-invariant $\bfV\mapsto \bfV^{G_{K_\infty}}$ while the second equivalence is given by taking $\Gamma_K$-pro-locally analytic vectors; the functors from the right to the left are always induced by scalar extension.

          \item For any $\bfV\in \Rep_{G_K}(\bfB_{\dR}^+)$ with the associated $\rD_{\rm Sen}(\bfV)\in \Rep_{\Gamma_K}(\widehat \bfO_{K_\infty})$, define 
          \[\phi_\bfV:=\lim_{\gamma\in \Gamma_K,\gamma\to 1}\frac{\log\gamma}{\log\chi(\gamma)}:\rD_{\rm Sen}(\bfV)\to \rD_{\rm Sen}(\bfV).\] 
          Then $\phi_\bfV$ is a $\Gamma_K$-equivariant $K_\infty$-linear operator such that the following Leibniz rule: For any $x\in \rD_{\rm Sen}(\bfV)$ and any $f\in K_\infty[[t]]$, we have
          \[\phi_\bfV(fx) = f\phi_\bfV(x)+t\partial_t(f)x.\]
          Moreover, there exists a natural quasi-isomorphism
          \[\rR\Gamma(G_K,\bfV)\otimes_KK_\infty\to \rR\Gamma(\rD_{\rm Sen}(\bfV),\phi_\bfV):=[\rD_{\rm Sen}(\bfV)\xrightarrow{\phi_\bfV}\rD_{\rm Sen}(\bfV)].\]
      \end{enumerate}
  \end{thm}

  As a consequence of Theorems \ref{thm:intro Sen-HT} and \ref{thm:intro Sen-dR}, we see that
  \begin{enumerate}
      \item[(HT)] A $C$-representation $V$ is Hodge--Tate if and only if $\phi_V$ is semi-simple with rational integer eigenvalues.

      \item[(dR)] A $\bfB_{\dR}^+$-representation $\bfV$ is de Rham if and only if the regular connection $(\rD_{\rm Sen}(\bfV)[\frac1t],\phi_\bfV)$ is trivial.
  \end{enumerate}
  By construction of $\phi_\bfV$, it is easy to see that for a $\bfB_{\dR}^+$-representation $\bfV$ with induced $C$-representation $V:=\bfV/t\bfV$, we have
  \[\rD_{\rm Sen}(\bfV)/t\rD_{\rm Sen}(\bfV) = \rD_{\rm Sen}(V)\]
  such that the Sen operator $\phi_{V}$ is induced from $\phi_\bfV$ as well. As a consequence, we see that a $\bfB_{\dR}^+$-representation $\bfV$ is strongly Hodge--Tate if and only if for any $\Gamma_K$-equivariant lattice $\rD\subset \rD_{\rm Sen}(\bfV)$ (so $\rD$ is sub-connection of $\rD_{\rm Sen}(\bfV)$), the restriction of $\phi_\bfV$ to $D/tD$ is semi-simple with rational integer eigenvalues.
  
  Using this, by considering some special lattice of $\rD_{\rm Sen}(\bfV)$, we are able to prove the following criterion for a $\bfB_{\dR}^+$-representation being strongly Hodge--Tate:
  \begin{enumerate}
      \item[(sHT)] A $\bfB_{\dR}^+$-representation $\bfV$ is strongly Hodge--Tate if and only if for some $n\gg 0$, the restriction of $\phi_V$ to $t^{-n}\rD_{\rm Sen}(\bfV)/t^n\rD_{\rm Sen}(\bfV)$, viewed as a $K_\infty$-linear operator, is semi-simple with rational integer eigenvalues (cf. Lemma \ref{lem:sHT via Sen operator}).
  \end{enumerate}
  Comparing (dR) with (sHT), we reduce Theorem \ref{thm:intro_fon} to the following linear-algebra-theoretical problem:
  \begin{itemize}
      \item For a regular connection $(D,\phi)$ over $\widehat \bfO_{K_\infty}$, $D[\frac1t]$ is trivial if and only if for some $n\gg 0$, the restriction of $\phi$ to $t^{-n}D/t^nD$, viewed as a $K_\infty$-linear operator, is semi-simple with rational integer eigenvalues.
  \end{itemize}
  Finally, one can conclude by (a special case of) Theorem \ref{thm:structure of sHT} (and Corollary \ref{cor:full rank for sHT}).

\subsection{Strategy for the proof of Theorem \ref{thm:intro_main}}\label{ssec:intro-strategy}
  Thanks to the recent development of $p$-adic Riemann--Hilbert correspondence \cite{Sch13,LZ17,DLLZ,GMWdRrel} etc. and arithmetic Sen theory over rigid analytic varieties \cite{Shi18,Pet23,MWJEMS,GMWdRrel} etc., we are able to prove Theorem \ref{thm:intro_main} by generalizing the argument for a single point $K$ above to the rigid analytic varieties.

  Let $X$ be a quasi-compact smooth rigid analytic variety over $K$. For any $1\leq n\leq \infty$, consider the ringed spaces 
  \[\calX_n:=(X_{C,\et},\calO_{\calX_n}:=\calO_X\widehat \otimes_K\bfB_{\dR,n}^+) \text{ and }X_{\widehat \bfO_{K_\infty,n}} = (X_\et,\calO_{X_{\widehat \bfO_{K_\infty,n}}}:=\calO_X\widehat \otimes_K\widehat \bfO_{K_\infty,n}),\]
  where $\bfB_{\dR,n}^+:=\bfB_{\dR}^+/t^n\bfB_{\dR}^+$ and $\widehat \bfO_{K_\infty,n}:=\widehat \bfO_{K_\infty}/t^n\widehat \bfO_{K_\infty}$ if $n<\infty$ while $\bfB_{\dR,\infty}^+:=\bfB_{\dR}^+$ and $\widehat \bfO_{K_\infty,\infty}:=\widehat \bfO_{K_\infty}$. Put 
  \[\bB_{\dR,n}^+:=\bB_{\dR}^+/t^n\bB_{\dR}^+\text{ and }\bB_{\dR,\infty}^+:=\bB_{\dR}^+.\]
  Then we have the following arithmetic $p$-adic Riemann--Hilbert correspondence, which was proved in \cite{GMWdRrel} based on the previous works of \cite{LZ17,Shi18,DLLZ,Pet23,MWJEMS} etc., generalizing Theorems \ref{thm:intro Sen-HT} and \ref{thm:intro Sen-dR}.
  \begin{thm}[Theorem \ref{thm:GMW-Riemann-Hilbert} and Construction \ref{construction:decompleted RH}]\label{thm:intro-GMW}
      Let $X$ be a quasi-compact smooth rigid analytic variety. Suppose that $1\leq n\leq \infty$.
      \begin{enumerate}
          \item We have the following equivalences of categories
          \[\Vect(X_v,\bB_{\dR,n}^+)\simeq \MIC_t^{G_K}(\calX_n)\simeq \MIC_t^{\Gamma_K}(X_{\widehat \bfO_{K_\infty},n})\]
          that are compatible with tensor products, duals and cohomologies, where $\Vect(X_v,\bB_{\dR}^+)$ denotes the category of $\bB_{\dR,n}^+$-local systems on $X_v$, $\MIC_t^{G_K}(\calX_n)$ denoted the category of $G_K$-equivariant integrable $t$-connections on $\calX_n$, and $\MIC_t^{\Gamma_K}(X_{\widehat \bfO_{K_\infty},n})$ denotes the category of $\Gamma_K$-equivariant integrable $t$-connections of $X_{\widehat \bfO_{K_\infty,n}}$.

          \item For any $\bV\in \Vect(X_v,\bfB_{\dR,n}^+)$ with the associated $(\rD_{\rm Sen}(\bV),\nabla_{\rD_{\rm Sen}(\bV)})\in \MIC_t^{\Gamma_K}(X_{\widehat \bfO_{K_\infty},n})$, define 
          \[\phi_\bV:=\lim_{\gamma\in \Gamma_K,\gamma\to 1}\frac{\log\gamma}{\log\chi(\gamma)}:\rD_{\rm Sen}(\bV)\to \rD_{\rm Sen}(\bV).\] 
          Then $\phi_\bV$ is a $\Gamma_K$-equivariant $(\calO_X\otimes_KK_\infty)$-linear operator such that the following Leibniz rule: For any $x\in \rD_{\rm Sen}(\bV)$ and any $f\in \calO_{X_{\widehat \bfO_{K_\infty,n}}}$, we have
          \[\phi_\bV(fx) = f\phi_\bV(x)+t\partial_t(f)x.\]
          Moreover, there exists a natural quasi-isomorphism
          \[\begin{split}\rR\Gamma(X_v,\bV)\otimes_KK_\infty\to &\rR\Gamma(X_{\widehat \bfO_{K_\infty,n}},\rD\rR(\rD_{\rm Sen}(\bV),\nabla_{\rD_{\rm Sen}(\bV)},\phi_{\bV}))\\
          &:=\rR\Gamma(X_{\widehat \bfO_{K_\infty,n}},[\rD\rR(\rD_{\rm Sen}(\bV),\nabla_{\rD_{\rm Sen}(\bV)})\xrightarrow{\phi_\bV}\rD\rR(\rD_{\rm Sen}(\bV),\nabla_{\rD_{\rm Sen}(\bV)})]),\end{split}\]
          where $\rD\rR(\rD_{\rm Sen}(\bV),\nabla_{\rD_{\rm Sen}(\bV)})$ denotes the associated de Rham complex of $(\rD_{\rm Sen}(\bV),\nabla_{\rD_{\rm Sen}(\bV)})$.
      \end{enumerate}
  \end{thm}
  Using this, similar to the classical case, we have the following criterion for a $\bB_{\dR}^+$-local system (resp. $v$-bundle) being de Rham (resp. Hodge--Tate).
  \begin{cor}[Lemma \ref{lem: HT-dR via Sen}]\label{cor:intro-dR via Sen}
      Keep notations as above.
      \begin{enumerate}
          \item Let $\bV\in \Vect(X_v,\widehat \calO_X)$ be a $v$-bundle. Then $\bV$ is Hodge--Tate if and only if $\phi_{\bV}$ is semi-simple with rational integer eigenvalues.

          \item Let $\bV\in \Vect(X_v,\bB_{\dR}^+)$ be a $\bB_{\dR}^+$-local system with the associated $t$-connection $\rD_{\rm Sen}(\bV)$. Then $\bV$ is de Rham if and only if $\big(\rD_{\rm Sen}(\bV)[\frac1t]\big)^{\phi_{\bV} = 0}$ is a vector bundle of rank $\rk(\bV)$.
      \end{enumerate}
  \end{cor}
  As a consequence, we see that for $\bV\in \Vect(X_v,\bB_{\dR}^+)$, being de Rham (resp. Hodge--Tate) is a purely arithmetic property: It has noting to do with the $t$-connection $\nabla_{\rD_{\rm Sen}(\bV)}$. Also, we see that
  \begin{enumerate}
      \item[(sHT)] A $\bB_{\dR}^+$-local system $\bV$ is strongly Hodge--Tate if and only if for any $\Gamma_K$-equivariant lattice $D\subset \rD_{\rm Sen}(\bV)$ as a \emph{sub-connection}, the restriction of $\phi_{\bV}$ to $D/tD$ is semi-simple with rational integer eigenvalues.
  \end{enumerate}
  Using this, by considering a special lattice of $\rD_{\rm Sen}(\bV)$, similar to the classical case, we are able to show the following proposition, which is the key ingredient to prove Theorem \ref{thm:intro_main}.
  \begin{lem}[Lemma \ref{lem:sHT via Sen operator}]\label{lem:intro-key}
      A $\bB_{\dR}^+$-local system $\bV$ is strongly Hodge--Tate if and only if for some $n\gg 0$, the restriction of $\phi_\bV$ to $t^{-n}\rD_{\rm Sen}(\bV)/t^n\rD_{\rm Sen}(\bV)$, as an $(\calO_X\otimes_KK_\infty)$-linear morphism, is semi-simple with rational integer eigenvalues.
  \end{lem}
  \begin{rmk}\label{rmk:suprising}
      According to Lemma \ref{lem:intro-key}, we see that for a $\bB_{\dR}^+$-local system, being strongly Hodge--Tate is still a local property on $X_\et$: If there exists an \'etale covering $\{X_i\to X\}_{i\in I}$ such that the restriction $\bV_{\mid_{X_i}}$ is strongly Hodge--Tate, then so is $\bV$. This is quite surprising to us; see Remark \ref{rmk:main-pitfall}.
  \end{rmk}
  Once Lemma \ref{lem:intro-key} is established, one can conclude Theorem \ref{thm:intro_main} from Corollary \ref{cor:full rank for sHT}. It is also worth mentioning that, accepting Lemma \ref{lem:intro-key}, one can also prove Theorem \ref{thm:intro_main} from Theorem \ref{thm:intro_fon} and the rigidity of de Rhamness: Suppose that $\bV$ is strongly Hodge--Tate. Then Lemma \ref{lem:intro-key} implies that for any classical point $x\in X$, the $\bfB_{\dR}^+$-representation $\bV_{x}$ of $G_{\kappa(x)}$ is also strongly Hodge--Tate and thus de Rham by Theorem \ref{thm:intro_fon}, yielding that $\bV$ is itself de Rham by the rigidity of de Rhamness of Liu--Zhu \cite{LZ17}.

\subsection{Two definitions of de Rhamness for $\BBdRp$-local systems}
 Let $X$ be a smooth rigid analytic variety over $K$. Being de Rham for a $\BBdRp$-local system $\bV$ was first introduced in \cite{Sch13}: Scholze constructed a peroid sheaf $\calO\bB_{\dR,{\rm Sch}}$ such that $\bV$ is de Rham if and only if there exists an integrable connection $\calM$ on $X$ such that
 \[\bV\otimes_{\BBdRp}\calO\bB_{\dR,{\rm Sch}}\cong \calM\otimes_{\calO_X}\calO\bB_{\dR,{\rm Sch}}.\]
 The period sheaf $\calO\bB_{\dR,{\rm Sch}}$ carries a filtration which is \emph{not} complete unlike the classical period ring $\bfB_{\dR}$ (cf. \cite[Rem. 2.2.11]{DLLZ}). Denote by  $\calO\bB_{\dR,{\rm LZ}}$ the completion of $\calO\bB_{\dR,{\rm Sch}}$. Then one can also use $\calO\bB_{\dR,{\rm LZ}}$ instead of $\calO\bB_{\dR,{\rm Sch}}$ to define de Rhamness for $\BBdRp$-local systems (cf. Definition \ref{dfn:dR-LZ}): $\bV$ is de Rham if and only if there exists an integrable connection $\calM$ on $X$ such that
 \[\bV\otimes_{\BBdRp}\calO\bB_{\dR,{\rm LZ}}\cong \calM\otimes_{\calO_X}\calO\bB_{\dR,{\rm LZ}}.\]
 It may be well-known to experts that these two definitions are equivalent but we could not find any reference. In Appendix \S\ref{sec:appendix}, we provide a proof for this as an application of Theorem \ref{thm:intro_main}.

\subsection{Organization}
  In Sections \S\ref{sec:linear algebra}-\S\ref{sec:sHT connection}, we study the regular connections over $X_{\widehat \bfO_{K_\infty,n}}$ when $X$ is affinoid, which (essentially) leads to the proof of Lemma \ref{lem:intro-key}, and give a classification of strongly Hodge--Tate regular connections. In sections \S\ref{sec:arithmetic RH}-\S\ref{sec:Sen theory}, we review the arithmetic $p$-adic Riemann--Hilbert correspondence and arithmetic Sen theory stated as Theorem \ref{thm:intro-GMW} and conclude Corollary \ref{cor:intro-dR via Sen}. Finally, we complete the proof of Theorem \ref{thm:intro_main} in Section \S\ref{sec:sHT is dR-LZ}. The Appendix \S\ref{sec:appendix} is devoted to comparing two definitions of de Rhamness for $\BBdRp$-local systems.
  
\subsection*{History and AI-statement}
We have the discussed question  in mind in around 2022, when both authors were working on several projects related to Sen theory and Fontaine theory.  
At around Sep. 2025, we found a (new) proof of Fontaine's original result as elaborated above, and we quickly realized that the argument also works in general case. We obtained all the results by Dec. 2025 without the use of AI, and Y.W. was invited to give talks about this topic at University of Science and Technology of China (Dec. 2025) and Chongqing University of Technology (Dec. 2025). 
The writing took us some time since then. During the process, ChatGPT was only used to assist with proof-reading. All mathematical results and proofs are our own, and we take full responsibility for the content of this article.

\subsection*{Acknowledgement} Over the years, we benefit from various discussions with Tongmu He, Yu Min, Gal Porat, Koji Shimizu concerning Sen theory (and Fontaine theory) in general. 
We would like to thank Miaofen Chen, Yichen Qin and Lingfei Yi for helpful discussion; we   thank   Ruochuan Liu, Jinbang Yang, Zebao Zhang and Yigeng Zhao for invitations to give talks on this topic at their institutes and would like to thank them for their interests and their institutes for the great hospitality. 

H.G. is partially supported by the National Natural Science Foundation of China under agreement NSFC-12471011.
Y.W. is supported by the National Natural Science Foundation of China (Grant No. 12601024), and partially supported by the CAS Project for Young Scientists in Basic Research (Grant No. YSBR-032).

\section{Linear algebra over $\widehat \bfO_R$}\label{sec:linear algebra}

In this section, we introduce the notion of adaptable modules over $\widehat \bfO_R = R[[t]]$ and study their basic properties.

\begin{notation}
 Let $K$ be a field of characteristic $0$. Let $R$ be a Noetherian $K$-algebra. For any $n\geq 1$, let 
 \[\widehat \bfO_{R,n}:=R\otimes_KK[t]/(t^n).\]
  Let\[ \widehat \bfO_R:=\widehat \bfO_{R,\infty} = \varprojlim_{n\geq 1}\widehat \bfO_{R,n}.\] 
 In particular, $\widehat \bfO_{R,1} = R$ and $\widehat \bfO_{R,n}$ is a Noetherian $K$-algebra for any $1\leq n\leq \infty$. 
 We always assume that $R$ is connected so that any finite projective $R$-module   has a constant rank.
\end{notation}

  
  \begin{dfn}\label{dfn:adaptable}
      For any $\widehat \bfO_R$-module $D$ and any $n\geq 0$, define $D[t^n]:=\{x\in D\mid t^nx = 0\}$. Let $D$ be a finitely generated $\widehat \bfO_R$-module.
      \begin{enumerate}
          \item[(1)] $D$ is called \emph{($t$-)torsion} if there exists some $N\geq 0$ such that $D = D[t^N]$. In this case, we call
          \[{\rm dp}(D):=\min\{n\mid D[t^n] = D\}\]
          the \emph{torsion depth} of $D$. If $D[t] = 0$, we say $D$ \emph{has no $t$-torsion}.

          \item[(2)] $D$ is called \emph{adaptable} if it admits a decomposition
          \[D \cong P_\infty\oplus\big(\oplus_{n\geq 1}P_n\big)\]
          with $P_n$ finite projective of rank $r_n(D)$ over $\widehat \bfO_{R,n}$ for any $1\leq n\leq \infty$. In this case, we call
          \[r(D):=r_{\infty}(D)+\sum_{n\geq 0}r_n(D)\]
          the \emph{essential rank} of $D$.  If, moreover, each $P_n$ above is finite free, then we say $D$ is \emph{strongly adaptable}. 
      \end{enumerate}
  \end{dfn}
  \begin{rmk}
      For an adaptable $D$, although the decomposition $D \cong \oplus_{n\in\bN\cup\{\infty\}}P_n$ is not canonical, but the integers $r_n(D)$ are canonical. Indeed, we have
      \[r_{\infty}(D) = \rk_{\widehat \bfO_R[1/t]}D[1/t]\]
      and for any $m\geq 0$, 
      \[r_{\infty}(D)+\sum_{n\geq m}r_n(D) = \rk_R(t^{m-1}D/t^mD).\]
      In particular, we have $r(D) = \rk_R(D/tD)$. If moreover, $D$ is torsion,then it is also finite projective as an $R$-module such that
      \[\rk_R(D) = \sum_{n\geq 0}nr_n(D).\]
  \end{rmk}
  We will only work with $D$ that is adaptable in application. 
  Here, we provide some basic lemmas that will be used later.
  \begin{lem}\label{lem:structure lemma}
      Let $D$ be a finitely generated $\widehat \bfO_R$-module.
      \begin{enumerate}
          \item[(1)] Suppose that $D$ is torsion with ${\rm dp}(D) = N$. Then $D$ is finite projective of rank $r$ over $\widehat \bfO_{R,N}$ if and only if $\overline D:=D/tD$ is finite projective of rank $r$ over $R$ and for each $1\leq n\leq N-1$, multiplication by $t$ induces an isomorphism of $R$-modules
          \[t^{n-1}D/t^nD\xrightarrow{\times t}t^nD/t^{n+1}D.\]
          In this case, there exists an isomorphism
          \[\iota:\overline D\otimes_R\widehat \bfO_{R,N}\to D\]
          which becomes the identity of $\overline D$ modulo $t$.

          \item[(2)] Suppose that $D$ has no $t$-torsion. Then $D$ is finite projective of rank $r$ over $\widehat \bfO_{R}$ if and only if $\overline D:=D/tD$ is finite projective of rank $r$ over $R$. In this case, there exists an isomorphism
          \[\iota:\overline D\otimes_R\widehat \bfO_{R}\to D\]
          which becomes the identity of $\overline D$ modulo $t$.
      \end{enumerate}
  \end{lem}
  \begin{proof}
      This follows from the same argument in last paragraph of the proof of \cite[Prop. 5.1.8]{EG21}.
  \end{proof}
  \begin{lem}\label{lem:projective submodule}
      Let $D$ be a finite generated $\widehat \bfO_{R,N}$-module with ${\rm dp}(D) = N$ such that $D/tD$ is finite projective over $R$. Let $P\subset D$ be a sub-$\widehat \bfO_{R,N}$-module. Suppose that $(P+tD)/tD$ is a direct summand of $D/tD$ and $P\cap D[t^{N-1}] = tP$. Then $P$ is finite projectiver over $\widehat \bfO_{R,N}$. 
  \end{lem}
  \begin{proof}
      Since $tP \subset P\cap tD\subset P\cap D[t^{N-1}] = tP$, we see that
      \[P/tP\cong (P+tD)/tD\]
      is finite projective as it is a direct summand of $D/tD$. It remains to show that for any $1\leq n\leq N-1$, the map
      \[t^{n-1}P/t^nP\xrightarrow{\times t}t^nP/t^{n+1}P\]
      is an isomorphism. It suffices to show that it is injective.
      
      We first show that for any $0\leq r\leq N$, $t^rP = P\cap D[t^{N-r}]$ by induction on $r$. 
      Note that this is obviously true when $r = 0,N$ and is true for $r = 1$ by assumption. 
      Suppose that the claim holds for some $1\leq r<N-1$, then it remains to show that
      \[P\cap D[t^{N-(r+1)}]\subset t^{r+1}P.\]
      For any $x\in P\cap D[t^{N-(r+1)}]$, by inductive hypothesis, there exists some $y\in P$ such that $x = t^ry$. As $t^{N-(r+1)}x = 0$, we have $t^{N-1}y = 0$; that is, $y\in D[t^{N-1}]$. So there exists some $z\in P$ such that $y = tz$ by assumption, yielding that $x = t^{r+1}z\in t^{r+1}P$ as desired.

      Thus, we are reduced to showing that the morphism
      \[(P\cap D[t^{N-(n-1)}])/(P\cap D[t^{N-n}])\xrightarrow{\times t} (P\cap D[t^{N-n}])/(P\cap D[t^{N-(n+1)}]) \]
      is injective. Since for any $x\in P\cap D[t^{N-(n-1)}]$ such that $tx\in D[t^{N-(n+1)}]$, it must be true that 
      \[t^{N-(n+1)}tx = t^{N-n}x = 0.\] 
      This forces $x\in D[t^{N-n}]$ and yields the desired injectivity.
  \end{proof}
  \begin{lem}\label{lem:direct summand}
      Let $D = P_1\oplus \cdots \oplus P_N$ be an adaptable torsion $\widehat \bfO_R$-module with ${\rm dp}(D) = N$ such that for any $1\leq i\leq N$, $P_i$ is finite projective over $\widehat \bfO_{R,i}$. Suppose that $D$ admits a decomposition as $R$-module
      \[D = \overline Q\oplus D[t^{N-1}]\]
      and let $Q$ be the sub-$\widehat \bfO_R$-module of $D$ generated by $\overline Q$. Then $Q = \overline Q\otimes_R\widehat \bfO_{R,N}$ is finite projective over $\widehat \bfO_{R,N}$ such that
      \[D = Q\oplus P_{N-1}\oplus\cdots \oplus P_1.\]
  \end{lem}
  \begin{proof}
      Note that as $R$-module, we have
      \[Q = \sum_{n\geq 0}t^n\overline Q = \overline Q+tQ.\]
      So for any $r\geq 0$, we have 
      \[t^rQ = t^r\overline Q + t^{r+1}Q.\] 
      Fix an $x\in t^r\overline Q\cap t^{r+1}Q$ with $r\leq N-1$ and write $x = t^ry$ for some $y\in \overline Q$. Then we have 
      \[t^{N-1}y = t^{N-(r+1)}x\in t^{N-(r+1)}t^{r+1}Q\subset t^ND = 0\]
      yielding that $y\in \overline Q\cap D[t^{N-1}] = 0$ and thus $x = 0$. So we have 
      \[t^rQ = t^r\overline Q \oplus t^{r+1}Q\] 
      and, by iteration, 
      \[Q = \overline Q\oplus tQ = \cdots = \overline Q\oplus t\overline Q\oplus\cdots \oplus t^{N-1}\overline Q.\]
      In particular, we have
      \[Q\cap tD = Q\cap D[t^{N-1}] = tQ.\]
       Since
      \[Q+tD/tD\cong Q/Q\cap tD = Q/tQ = \overline Q\]
      is a direct summand of $\overline Q\oplus (D[t^{N-1}]/tD) = D/tD$, by Lemma \ref{lem:projective submodule}, $Q$ is finite projective over $\widehat \bfO_{R,N}$ and thus by construction
      \[Q = \overline Q\otimes_R\widehat \bfO_{R,N}\]

      Put $P:= P_{N-1}\oplus \cdots \oplus P_1$ for short. It remains to show that the morphism
      \[\iota: Q\oplus P\to D\] 
      sending $(x,y)$ to $x+y$ is an isomorphism.
      It suffices to show that the induced morphism
      \[Q = (Q\oplus P)/P\to D/P = P_N\]
      is an isomorphism. However, since both $Q$ and $P_N$ are finite projective over $\widehat \bfO_{R,N}$, noting that
      \[Q/tQ = (Q+D[t^{N-1}])/D[t^{N-1}] =D/D[t^{N-1}] = (P_N+D[t^{N-1}])/D[t^{N-1}] = P_N/tP_N,\]
      one can conclude by Nakayama's Lemma.

  \end{proof}

  \begin{lem}\label{lem:adaptablity}
      Let $D$ be a finite generated $\widehat \bfO_{R,N}$-module with torsion depth $N$. Then $D$ is adaptable if and only if for any $0\leq n\leq N-1$, $t^nD/t^{n+1}D$ is finite projective over $R$.
  \end{lem}
  \begin{proof}
      We only need to show that if $t^nD/t^{n+1}D$ is finite projective for any $0\leq n\leq N-1$, then $D$ is adaptable. 

      We claim that there are finite projective $R$-modules $\overline P_{N-n}\subset D[t^{N-n}]$ for $0\leq n\leq N-1$ satisfying the following conditions:
      \begin{enumerate}
          \item[(a)] For any $n$, we have $D[t^{N-n}] = D[t^{N-(n+1)}]\oplus \overline P_{N-n}\oplus t\overline P_{N-(n-1)}\oplus \cdots \oplus t^n\overline P_N$.

          \item[(b)] The sub-$\widehat \bfO_R$-module $P_{N-n} = \sum_{i=0}^{N-n-1}t^i\overline P_{N-n}$ of $D[t^{N-n}]$ generated by $\overline P_{N-n}$ is finite projective over $\widehat \bfO_{R,N-n}$ and admits a decomposition as $R$-module
          \[P_{N-n} = \oplus_{i=0}^{N-n-1}t^i\overline P_{N-n}.\]

          \item[(c)] For any $0\leq r\leq N-(n+1)$, $t^rD[t^{N-n}]/t^{r+1}D[t^{N-n}]$ is finite projective over $R$.
      \end{enumerate}
      Granting the claim, consider the morphism of $\widehat \bfO_{R,N}$-modules
      \[\iota:\oplus_{n = 1}^NP_n=:D^\prime\to D.\]
      Since $\iota$ induces an isomorphism
      \[D^{\prime}[t^{N-n}]/D^\prime[t^{N-(n+1)}] \xrightarrow{\cong} \overline P_{N-n}\oplus t\overline P_{N-(n-1)}\oplus \cdots \oplus t^n\overline P_N = D[t^{N-n}]/D[t^{N-(n+1)}],\]
      it then follows that $\iota$ is an isomorphism itself.

      It remains to prove the claim by induction on $n$. When $n = 0$, consider the short exact sequence
      \[0\to D[t^{N-1}]\to D\xrightarrow{\times t^{N-1}}t^{N-1}D\to 0.\]
      As $t^{N-1}D$ is finite projective over $R$, there exists a sub-$R$-module $\overline P_N$ of $D$ such that $t^{N-1}\overline P_N = t^{N-1}D$ and
      \[D = D[t^{N-1}]\oplus \overline P_N.\]
      That is, the condition $(a)$ holds true. 
      
      Let $P_N:=\sum_{i = 0}^{N-1}t^i\overline P_N$ be the sub-$\widehat \bfO_{R,N}$-module of $D$ generated by $\overline P_N$. By the same argument in the first paragraph of the proof of Lemma \ref{lem:direct summand}, we see that $P_N = \overline P_N\otimes_R\widehat \bfO_{R,N}$ is finite projective over $\widehat \bfO_{R,N}$. So the condition $(b)$ holds true. This completes the proof when $n = 0$ (because the condition (c) holds trivially).

      For general $n\geq 1$, by inductive hypothesis, we already have finite projective $R$-modules $\overline P_N,\dots, \overline P_{N-(n-1)}$ satisfying the desired conditions $(a)-(c)$. In particular, we have
      \[D[t^{N-(n-1)}] = D[t^{N-n}]\oplus \overline P_{N-(n-1)}\oplus\cdots\oplus t^{n-1}\overline P_N.\]
      Put $\overline Q:=\overline P_{N-(n-1)}\oplus\cdots\oplus t^{n-1}\overline P_N$. So we have
      \begin{equation}\label{equ:adaptablity-I}
          D[t^{N-(n-1)}] = D[t^{N-n}]\oplus \overline Q.
      \end{equation}
      The inductive hypothesis implies that the sub-$\widehat \bfO_{R,N-(n-1)}$-module 
      $Q$ generated by $\overline Q$ is finite projective over $\widehat \bfO_{R,N-(n-1)}$ such that 
      \begin{equation}\label{equ:adaptablity-II}
          Q = \oplus_{i=0}^{N-n}t^i\overline Q = P_{N-(n-1)}\oplus\cdots\oplus t^{n-1}P_N.
      \end{equation}
      So for any $0\leq r\leq N-n$, we have
      \[Q\cap t^rD[t^{N-n}]\subset Q\cap D[t^{N-(n+r)}] = t^{r+1}Q.\]
      Since $t^rD[t^{N-(n-1)}] = t^rD[t^{N-n}]+t^r Q$ (cf. \eqref{equ:adaptablity-I}), it follows from \eqref{equ:adaptablity-II} that
      \begin{equation}\label{equ:adaptablity-III}
          t^rD[t^{N-(n-1)}] = t^rD[t^{N-n}]\oplus t^r \overline Q.
      \end{equation}
      As $t^{r+1}D[t^{N-(n-1)}] \subset t^rD[t^{N-n}]$, it follows that
      \begin{equation}\label{equ:adaptablity-IV}
          t^rD[t^{N-(n-1)}]/t^{r+1}D[t^{N-(n-1)}] = t^rD[t^{N-n}]/t^{r+1}D[t^{N-(n-1)}]\oplus t^r \overline Q.
      \end{equation}
      As $t^rD[t^{N-(n-1)}]/t^{r+1}D[t^{N-(n-1)}]$ is finite projective over $R$ by inductive hypothesis, we see that $t^rD[t^{N-n}]/t^{r+1}D[t^{N-(n-1)}]$ is also finite projective over $R$ as well. That is, the last term of the following short exact sequence
      \[0\to t^{r+1}D[t^{N-(n-1)}]/t^{r+1}D[t^{N-n}]\to t^rD[t^{N-n}]/t^{r+1}D[t^{N-n}]\to t^rD[t^{N-n}]/t^{r+1}D[t^{N-(n-1)}]\to 0\]
      is finite projective over $R$. Since the first term is isomorphic to $t^{r+1}\overline Q$ by \eqref{equ:adaptablity-IV} and thus finite projective over $R$, we see that $t^rD[t^{N-n}]/t^{r+1}D[t^{N-n}]$ is also finite projective. So the condition $(c)$ holds true for $n$.

      Since $t^{N-(n+1)}D[t^{N-(n-1)}]/t^{N-n}D[t^{N-(n-1)}]$ admits a decomposition,
      \begin{equation*}
          \begin{split}
              t^{N-(n+1)}D[t^{N-(n-1)}]/t^{N-n}D[t^{N-(n-1)}] = &(t^{N-(n+1)}D[t^{N-n}]\oplus t^{N-(n+1)}\overline Q)/t^{N-n}Q\quad \text{(cf. \eqref{equ:adaptablity-III})}\\
              = &t^{N-(n+1)}D[t^{N-n}]/t^{N-n}Q\oplus t^{N-(n+1)}\overline Q,
          \end{split}
      \end{equation*}
      we see that
      $t^{N-(n+1)}D[t^{N-n}]/t^{N-n}Q$ is finite projective and thus $t^{N-(n+1)}D[t^{N-n}]$ admits a decomposition
      \[t^{N-(n+1)}D[t^{N-n}] = \overline M\oplus t^{N-n}Q = \overline M\oplus t^{N-n}\overline Q\]
      for some finite projective $R$-module $\overline M$.
      Now, consider the short exact sequence
      \[0\to D[t^{N-(n+1)}]\to D[t^{N-n}]\xrightarrow{\times t^{N-(n+1)}}t^{N-(n+1)}D[t^{N-n}]( = \overline M\oplus t^{N-n}\overline Q)\to 0.\]
      Let $\overline P_{N-n}\subset D[t^{N-n}]$ be a finite projective $R$-module lifting $\overline M$. So the multiplication by $t^{N-(n+1)}$ induces a surjection 
      \[\overline P_{N-n}+t\overline Q\to \overline M\oplus t^{N-n}\overline Q.\]
      By counting rank, we see that this is an isomorphism and thus 
      \[\overline P_{N-n}+t\overline Q = \overline P_{N-n}\oplus t\overline Q.\]
      Since we have verified the condition for $D[t^{N-n}]$, by the same argument at the very beginning of the proof, we see that the sub-$\widehat \bfO_{R,N-n}$-module $\sum_{i=0}^{N-n-1}t^i(\overline P_{N-n}\oplus t\overline Q)$ of $D[t^{N-n}]$ generated by $\overline P_{N-n}\oplus t\overline Q$ is finite projective over $\widehat \bfO_{R,N-n}$ such that
      \[\sum_{i=0}^{N-n-1}t^i(\overline P_{N-n}\oplus t\overline Q) = \oplus_{i=0}^{N-n-1}t^i(\overline P_{N-n}\oplus t\overline Q) = (\oplus_{i=0}^{N-n-1}t^i\overline P_{N-n})\oplus tQ\]
      and 
      \[D[t^{N-n}] = D[t^{N-(n+1)}]\oplus(\overline P_{N-n}\oplus t\overline Q) = D[t^{N-(n+1)}]\oplus(\overline P_{N-n}\oplus \cdots\oplus t^n\overline P_N).\]
      So the condition $(a)$ holds true.
      
      Let $P_{N-n}$ be the sub-$\widehat \bfO_{R,N-n}$-module of $D[t^{N-n}]$ generated by $\overline P_{N-n}$. Then we have
      \[P_{N-n} = \oplus_{i=0}^{N-n-1}t^i\overline P_{N-n}\]
      such that
      \[\sum_{i=0}^{N-n-1}t^i(\overline P_{N-n}\oplus t\overline Q) =  P_{N-n}\oplus tQ.\]
      Since the left hand side is finite projective over $\widehat \bfO_{R,N-n}$, so is $P_{N-n}$. This verifies the condition $(b)$.

      Now we have verified all the conditions $(a),(b)$ and $(c)$ for $n$ and thus complete the proof. 
  \end{proof}

  The following projectivity criterion will be used in \S\ref{sec:sHT is dR-LZ}.
  
  \begin{lem}\label{lem:torsionfree projectivity}
      Let $Q\subset P$ be an inclusion of $\widehat \bfO_R$-modules. Suppose that $P$ is finite projective of rank $r$ over $\widehat \bfO_R$ and there exists some $N\geq 1$ such that $t^NP\subset Q$. If both $P/Q$ and $Q/t^NP$ are finite projective as $R$-modules, then $Q$ is a finite projective $\widehat \bfO_R$-module of rank $r$.
  \end{lem}
  \begin{proof}
      As $R$ is Noetherian, $Q$ is finite presented. Let $\Fitt_s(Q)$ be the $s$-th Fitting ideal of $Q$. By \cite[Tag 07ZD]{Sta}, it suffices to show that
      \[\Fitt_{r-1}(Q) = 0\subset \widehat \bfO_R = \Fitt_r(Q).\]

      As $P[1/t] = Q[1/t]$ is finite projective of rank $r$ over $\widehat \bfO_R[1/t]$, by \cite[Tag 07ZA(3)]{Sta}, we have
      \[\Fitt_{r-1}(Q)[1/t] = 0\subset \widehat \bfO_R[1/t] = \Fitt_r(Q)[1/t].\]
      So we have
      \[\Fitt_{r-1}(Q) = 0 \text{ and }(t^n)\subset \Fitt_r(Q)\]
      for some $n\geq 0$.
      It remains to show that $\Fitt_r(Q) = \widehat \bfO_R$. 

      If this is not true, there exists a maximal ideal $\frakP\subsetneq\widehat \bfO_R$ such that $\Fitt_r(Q)\subset \frakP$.
      As $t^n\in \Fitt_r(Q)$, we see that $t\in\frakP$ and thus there exists a maximal ideal $\frakp\subset R$ such that
      \[\frakP = (\frakp,t).\]
      Denote by $\kappa:=\kappa(\frakp)$ the residue field of $R$ at $\frakp$ and put $\widehat \bfO_{\kappa} := \kappa[[t]]$. 

      Note that for each finitely generated $\widehat \bfO_{R,N}$-module $D$, we have
      \[D \otimes_{\widehat \bfO_R}\widehat \bfO_{\kappa} = D\otimes_R\kappa.\]
      Consider the short exact sequence
      \[0\to Q/t^NP\to P/t^NP\to P/Q\to 0.\]
      As $P/Q$ is finite projective as $R$-module, we get a short exact sequence
      \[0\to Q/t^NP\otimes_R\kappa\to P/t^NP\otimes_R\kappa\to P/Q\otimes_R\kappa\to 0\]
      which amounts to the exact sequence
      \[0\to Q/t^NP\otimes_{\widehat \bfO_R}\widehat \bfO_{\kappa}\to P/t^NP\otimes_{\widehat \bfO_R}\widehat \bfO_{\kappa}\to P/Q\otimes_{\widehat \bfO_R}\widehat \bfO_{\kappa}\to 0.\]
      This also gives a short exact sequence
      \[0\to \Tor_{\widehat \bfO_R}^1(Q/t^NP,\widehat \bfO_{\kappa})\to\Tor_{\widehat \bfO_R}^1(P/t^NP,\widehat \bfO_{\kappa})\to\Tor_{\widehat \bfO_R}^1(P/Q,\widehat \bfO_{\kappa})\to 0.\]
      As $P$ is finite projective, we see that 
      \[\Tor_{\widehat \bfO_R}^1(P/t^NP,\widehat \bfO_{\kappa}) = 0\]
      which implies that
      \[\Tor_{\widehat \bfO_R}^1(Q/t^NP,\widehat \bfO_{\kappa}) = 0 =\Tor_{\widehat \bfO_R}^1(P/Q,\widehat \bfO_{\kappa}).\]
      Using this, it is easy to see that we have inclusions
      \[t^N(P\otimes_{\widehat \bfO_R}\widehat \bfO_{\kappa}) = t^NP\otimes_{\widehat \bfO_R}\widehat \bfO_{\kappa} \subset Q\otimes_{\widehat \bfO_R}\widehat \bfO_{\kappa}\subset P\otimes_{\widehat \bfO_R}\widehat \bfO_{\kappa}.\]
      As $\kappa$ is a field, $Q\otimes_{\widehat \bfO_R}\widehat \bfO_{\kappa}$ is finite free of rank $r$ over $\widehat \bfO_{\kappa}$.
      By \cite[\href{https://stacks.math.columbia.edu/tag/07ZA}{Tag 07ZA(3)}]{Sta} again, we have
      \[\widehat \bfO_{\kappa}\cdot\Fitt_r(Q) = \widehat \bfO_{\kappa},\]
      which implies that there exists some $a\in \Fitt_r(Q)$ such that
      \[a-1\in \Ker(\widehat \bfO_R\xrightarrow{\mod \frakp} \widehat \bfO_{\kappa})\subset \frakP.\]
      As $\Fitt_r(Q)\subset \frakP$, this forces 
      \[1\in a+\frakP \subset \frakP,\]
      which is a contradiction as desired.
  \end{proof}

\section{Strongly Hodge--Tate connections over $\widehat \bfO_R$}\label{sec:sHT connection}

We introduce the notion of strongly Hodge--Tate
regular connections in this section. We will give a linear-algebraic characterization of strong Hodge--Tateness of regular connections (cf. Proposition \ref{prop:eigen-decomposition for strongly HT}) and then classify all the adaptable strongly Hodge--Tate regular connections (cf. Theorem \ref{thm:structure of sHT}). As a consequence, we show a criterion for a regular connection $(D,\phi)$ having the full rank horizontal sections $D^{\phi = 0}$ (cf. Corollary \ref{cor:full rank for sHT}), which will be used to prove our main result (Theorem \ref{thm:intro_main}).

   Keep notations as before.
   Consider the differential operator 
  \[\phi: = t\frac{\rd }{\rd t} :\widehat \bfO_R\to \widehat \bfO_R.\]
  It extends to a differential operator 
  \[\phi: \widehat \bfO_R[\frac1t]\to \widehat \bfO_R[\frac1t]\]
  such that for any $n\in \bZ$, $t^{-n}\widehat \bfO_R\subset \widehat \bfO_R[\frac1t]$ is stable under $\phi$. So for any $n\geq 1$, $\phi$ induces a derivation
  \[\phi:\widehat \bfO_{R,n}\to \widehat \bfO_{R,n}.\]
 
  \begin{dfn}\label{dfn:regular connection}
      Suppose that $\bfO\in \{\widehat \bfO_R,\widehat \bfO_{R,n},\widehat \bfO_R[\frac1t]\}$.
      By a regular connection over $\bfO$, we mean a pair $(D,\phi_D)$ such that $D$ is a finitely generated over $\bfO$ and $\phi_D$ is an $R$-linear morphism satisfying the Leibniz rule with respect to $\phi:\bfO\to   \bfO$ in the sense that for any $f\in   \bfO$ and any $x\in D$, we have
      \[\phi_D(fx) = \phi(f)x+f\phi_D(x).\]
      A regular connection $(D,\phi_D)$ over $\widehat \bfO_R$ is called \emph{torsion, resp. (strongly) adaptable}, if its underlying $\widehat \bfO_R$-module $D$ is so.  
  \end{dfn}
  
  In what follows, when the context is clear, we just say that $D$ is a connection and write $\phi$ instead of $\phi_D$ for short. 

\subsection{(Strongly) Hodge--Tate connections}\label{ssec:sHT connection}
\begin{lemma}\label{lem:trivial lemma}
 Let $(D,\phi)$ be a  torsion regular connection over $\widehat \bfO_R$.
Let $m\in \bZ$. Let $\{e_i\}_{i\geq m}$ be an increasing sequence of integers in $\mathbb{Z}_{\geq 1}$. Then $\oplus_{i\geq m}D^{(\phi-i)^{e_i} = 0}\subset D$ defines a sub-connection of $D$.
\end{lemma}  
\begin{proof}
As $\oplus_{i\geq m}D^{(\phi-i)^{e_i} = 0}$ is stable under $\phi$, we only need to show it is an $\widehat \bfO_R$-module; in other words, it is stable under the multiplication by $t$.
This follows from the fact that:
 \[tD^{(\phi-r)^e = 0}\subset D^{(\phi-(r+1))^e = 0}.\]
 (Note this is why we require the sequence $\{e_i\}_{i\geq m}$ to be increasing). 
\end{proof}

\begin{dfn}\label{dfn:Hodge--Tate regular connection}
      Let $(D,\phi)$ be a regular connection over $\widehat \bfO_R$. 
      \begin{enumerate}
          \item We say $D$ is \emph{Hodge--Tate} if the inclusion
      \[\oplus_{n\in\bZ}(D/tD)^{\phi=n}\hookrightarrow D/tD\]
      is an isomorphism; equivalently, if the polynomial $\prod_{n=-N}^N(\phi-n)$ kills $D/tD$ for some $N \gg 0$.
      In this case, define the finite set of exponents as 
      \[\calE(D):=\{n\in \bZ\mid (D/tD)^{\phi = n}\neq 0\}.\]   

      \item We say $D$ is \emph{strongly Hodge--Tate} if any sub-connection of $D$ is Hodge--Tate. 
      \end{enumerate}
  \end{dfn}

\begin{lemma} \label{cor:sub-quotient}
       Let $D$ be a strongly Hodge--Tate regular connection. Let $D'$ be a sub-connection. Then both $D'$ and $D/D'$ are strongly Hodge--Tate. 
\end{lemma}
\begin{proof}
    The case with $D'$ is obvious. For $D/D'$,        a sub-connection of $D/D'$ is of the form $M/D'$ where $M \subset D$ is a sub-connection; the mod $t$ reduction of $M/D'$ is a quotient of $M/tM$ and hence is also Hodge--Tate.
\end{proof}

  \begin{lem}\label{lem:eigen-decomposition}
      Let $D$ be a   Hodge--Tate regular connection.
\begin{enumerate}
\item  For any $n\geq 1$, $t^n D$ is also Hodge--Tate and
      \[\calE(t^nD)\subset \{\lambda+n\mid \lambda\in \calE(D)\}.\]
      
      \item Suppose that $D$ is torsion with $\rm{dp}(D)=N$.  Let  $\Omega:=\cup_{i=0}^{N-1}\calE(t^iD)$      be a finite set of integers. Put $P(T) = \prod_{a\in\Omega}(T-a)$. Then $P(\phi)^N(D) = 0$. Equivalently, the inclusion
      \[\oplus_{a\in \Omega} D^{(\phi - a )^N = 0}\hookrightarrow D\]
      is an isomorphism.
\end{enumerate}     
  \end{lem}
  \begin{proof}
 Item (1). It suffices to deal with the case for $n= 1$.
      As $D$ is Hodge--Tate, there are elements $x_1,\dots,x_s\in D$ generating $D$ as an $\widehat \bfO_R$-module such that 
      \[\phi(x_i)\equiv \lambda_ix_i\mod tD\]
      for some $\lambda_i\in \calE(D)$. Then $tD$ is generated by $tx_1,\dots, tx_s$ such that
      \[\phi(tx_i) = tx_i+t\phi(x_i) \equiv (\lambda_i+1)tx_i\mod t^2D.\]
      Thus, $tD$ is Hodge--Tate and such that $\calE(tD)\subset\{\lambda+1\mid \lambda\in \calE(D)\}$ as desired.
 
Consider Item (2).     Item (1) implies that $P(\phi)$ kills each $t^iD/t^{i+1}D$; one can inductively see $P(\phi)^N$  kills $D/t^ND=D$. \end{proof}

  \begin{prop}\label{prop:eigen-decomposition for strongly HT}
      Let $D$ be a  torsion regular connection with ${\rm dp}(D) = N$. Then the following statements are equivalent:
      
      \begin{enumerate}
          \item  $D$ is strongly Hodge--Tate.


          \item  The inclusion $\oplus_{n\in\bZ}D^{\phi = n}\hookrightarrow D$ is an isomorphism of $R$-modules. That is: $\phi$ is semi-simple on $D$ with rational integer eigenvalues.
      \end{enumerate}
  \end{prop}
  \begin{proof}

We prove $(2)\Rightarrow(1)$. Let $D^\prime\subset D$ be any sub-connection. Then $\phi$ is semi-simple  with $\bZ$-eigenvalues on $D'$  and hence also on $D^{\prime}/tD^{\prime}$; thus   $D^\prime$ is Hodge--Tate as desired.

 
     It remains to prove $(1)\Rightarrow(2)$. As $D$ is Hodge--Tate, Lemma \ref{lem:eigen-decomposition} implies that
      \[\oplus_{n\in \bZ}D^{(\phi-n)^N = 0} = D.\]
      It suffices to show that for any $n\in \bZ$, we have
      \[D^{(\phi-n)^N = 0} = D^{\phi = n}.\]
      If otherwise, let $m$ be the maximal integer satisfying 
\begin{equation} \label{eq:max_m_sht}
D^{(\phi-m)^N = 0}\neq D^{\phi = m}.
\end{equation}      
      In particular, we have $N\geq 2$. Consider 
      \[D^{\prime} = D^{(\phi-m)^N = 0}\oplus \left(\oplus_{b>m}D^{(\phi-b)^N = 0} \right);\]
      it is a sub-connection  of $D$ by Lemma \ref{lem:trivial lemma}. Since
      \[tD^{\prime}\subset \oplus_{b>m}D^{(\phi-b)^N = 0}=\oplus_{b>m}D^{\phi = b},\] 
      the composite
      \[D^{(\phi - m)^N = 0}\hookrightarrow D^{\prime}\to D^{\prime}/tD^{\prime}\]
      is an injection.
      
      We claim that the above forces 
      \[D^{(\phi - m)^N = 0} = D^{\phi = m},\]
      which will contradict \eqref{eq:max_m_sht}.
      Indeed, let $x\in D^{(\phi-m)^N=0}$. Its reduction modulo $t$ is contained in $(D^\prime/tD^\prime)^{(\phi-m)^N = 0}$ because $D^{\prime}/tD^{\prime}$ is Hodge--Tate. So we get
      \[\phi(x) \equiv mx\mod tD^\prime,\]
      which forces that
      \[(\phi-m)(x)\in (D^{(\phi- m)^{N-1}=0}\cap tD^\prime)\subset  (D^{(\phi- m)^{N-1}=0}\cap (\oplus_{b>m}D^{\phi = b})) = 0,\]
      which implies that $x\in D^{\phi = m}$. 
\end{proof}

\begin{cor}
    Let $D$ be a regular connection, and suppose that $D$ has no $t$-torsion and is $t$-adically complete. Then the following statements are equivalent:
    \begin{enumerate}
        \item[(1)] $D$ is strongly Hodge--Tate.

        \item[(2)] The natural morphism
        \[
            \widehat{\bigoplus}_{n\in\bZ}D^{\phi=n}\longrightarrow D
        \]
        is an isomorphism of $\widehat \bfO_R$-modules.
    \end{enumerate}
    Here, the completed direct sum denotes the $t$-adic completion of the algebraic direct sum; more precisely,
    \[
        \widehat{\bigoplus}_{n\in\bZ}D^{\phi=n}
        :=
        \varprojlim_N
        \frac{\bigoplus_{n\in\bZ}D^{\phi=n}}
        {t^N\bigl(\bigoplus_{n\in\bZ}D^{\phi=n}\bigr)}.
    \]
    Notice that $tD^{\phi=n}\subset D^{\phi=n+1}$, so the algebraic direct sum is stable under multiplication by $t$.
\end{cor}

\begin{proof} (1) $\Rightarrow$ (2). 
    Suppose   that $D$ is strongly Hodge--Tate, and put
    \[
        D_{\mathrm{alg}}:=\bigoplus_{n\in\bZ}D^{\phi=n}.
    \]
    By Lemma \ref{cor:sub-quotient}, $D/t^ND$ is strongly Hodge--Tate for every $N\geq 1$. Hence Proposition \ref{prop:eigen-decomposition for strongly HT} gives
    \begin{equation} \label{eq:dtnd-decomp}
        D/t^ND=\bigoplus_{n\in\bZ}(D/t^ND)^{\phi=n}.
    \end{equation} 
    We claim that for any $M>N$, the transition morphism
    \[
        (D/t^{M}D)^{\phi=n}\longrightarrow (D/t^ND)^{\phi=n}
    \]
    is surjective. Indeed, given an eigenvector in the target, one can lift it arbitrarily to $D/t^{M}D$ and then take its component of eigenvalue $n$ according to \eqref{eq:dtnd-decomp}.
    As $D$ is $t$-adically complete, the above implies that   the natural morphism
    \[
        D^{\phi=n}\longrightarrow (D/t^ND)^{\phi=n}
    \]
    is surjective.  As a result, the natural morphism
    \[
        D_{\mathrm{alg}}/t^ND_{\mathrm{alg}}\longrightarrow D/t^ND
    \]
    is surjective.   To conclude, it suffices to show the above map is also injective. Let
    \[
        x=\sum_n x_n\in D_{\mathrm{alg}}\cap t^ND,
        \qquad x_n\in D^{\phi=n},
    \]
    where only finitely many $x_n$ are nonzero. The uniqueness of $x_n$ and the  eigenspace decomposition  \eqref{eq:dtnd-decomp} implies that each $x_n$ belongs to $t^ND$. Write $x_n=t^Ny_n$ for some $y_n\in D$; since $D$ is $t$-torsionfree, we have $y_n\in D^{\phi=n-N}$. Therefore $x_n\in t^ND_{\mathrm{alg}}$ for every $n$ and we conclude.

   (2) $\Rightarrow$ (1). Let $D'\subset D$ be a sub-connection. For every $N\geq 1$, condition (2) gives
    \[
        D/t^ND\cong
        \frac{\bigoplus_{n\in\bZ}D^{\phi=n}}
        {t^N\bigl(\bigoplus_{n\in\bZ}D^{\phi=n}\bigr)}.
    \]
    Note $t^ND^{\phi=n-N}=(t^ND)^{\phi=n}$ since $D$ is $t$-torsionfree.
    Thus \[
    D/t^ND
    \cong
    \bigoplus_{n\in\bZ}
    \frac{D^{\phi=n}}{t^ND^{\phi=n-N}}.
\] 
    In particular, $\phi$ is semi-simple on $D/t^ND$  with $\bZ$-eigenvalues (as it is so on the RHS); the same is then also true for its  $\phi$-stable submodule
    \[
        (D'+t^ND)/t^ND\cong D'/(D'\cap t^ND). \]
    Since $\widehat \bfO_R$ is Noetherian, the Artin--Rees lemma gives some $N\gg 0$ such that
    \[
        D'\cap t^ND\subset tD'.
    \]
    Therefore $D'/tD'$ is a quotient of $D'/(D'\cap t^ND)$, and hence $\phi$ acts semisimply on $D'/tD'$ with $\bZ$-eigenvalues; thus $D'$ is Hodge--Tate. Since this holds for every sub-connection $D'\subset D$, the connection $D$ is strongly Hodge--Tate.
\end{proof}

  \begin{cor}
      \begin{enumerate}
          \item[(1)] Any sub-quotient of a strongly Hodge--Tate torsion regular connection is also strongly Hodge--Tate.

          \item[(2)] Let $D_1$ and $D_2$ be two torsion regular connections. Then $D_1\oplus D_2$ is (strongly) Hodge--Tate if and only if both $D_1$ and $D_2$ are (strongly) Hodge--Tate.
      \end{enumerate}
  \end{cor}
  \begin{proof}
      This follows from the equivalence $(1)\Leftrightarrow(2)$ in Proposition \ref{prop:eigen-decomposition for strongly HT}.
  \end{proof}

\subsection{Classification of adaptable strongly Hodge--Tate regular connections} \label{ssec:classify sHT} 
  
  We are going to classify adaptable strongly Hodge--Tate regular connections by using Proposition \ref{prop:eigen-decomposition for strongly HT}.
  \begin{construction}\label{construction:obvious connection}
  \begin{enumerate}
  \item  
      For any $1\leq n\leq \infty$ and any $r\in \bZ$, define 
      \[(\widehat \bfO_{R,n}\{r\},\phi_{\widehat \bfO_{R,n}\{r\}}):= (t^r\widehat \bfO_R/t^{r+n}\widehat \bfO_R,t\frac{\rd}{\rd t})\]
      to be the sub-quotient of $(\widehat \bfO_{R,n}[\frac{1}{t}],t\frac{\rd}{\rd t})$; that is, $\widehat \bfO_{R,n}\{r\} = \widehat \bfO_{R,n}\cdot e$ is finite free of rank $1$ over $\widehat \bfO_{R,n}$ which admits a basis $e$ such that
      \[\phi_{\widehat \bfO_{R,n}\{r\}}(e) = re.\]

   \item    For any finite projective $\widehat \bfO_{R,n}$-module $P$ and any $r\in\bZ$, up to isomorphism, there is a \emph{unique} way to equip $P$ with a regular connection $\phi$ so that 
    \[(P,\phi)\cong P^{\phi = r}\otimes_R(\widehat \bfO_{R,n},\phi_{\widehat \bfO_{R,n}}):\]
    Indeed, if $\phi_1$ and $\phi_2$ are both two regular connections on $P$ such that
 \[(P,\phi_i)\cong P^{\phi_i = r}\otimes_R(\widehat \bfO_{R,n},\phi_{\widehat \bfO_{R,n}}),\] 
 then by Lemma \ref{lem:structure lemma}, we have isomorphisms of $R$-modules
 \[P^{\phi_1 = r}\cong \overline P=P/tP\cong P^{\phi_2 = r},\]
 which yields an isomorphism 
 \[(P,\phi_1)\cong (P,\phi_2).\]
 Denote this regular connection by $(P\{r\},\phi_{P\{r\}})$, which is clearly strongly Hodge--Tate by construction.
  \end{enumerate}
  \end{construction}

\begin{lemma}\label{lem:special case}
 Let $(D,\phi)$ be a finite projective regular connection over $\widehat \bfO_{R,N}$ of torsion depth $N$, and suppose it is  strongly Hodge--Tate. 
 Then the reduction map $D \to D/tD$ admits a (in general non-unique) $\phi$-equivariant $R$-linear section map $s: D/tD \to D$ (where $D/tD$ is equipped with the reduced connection), which then induces an isomorphism of regular connections
\[s\otimes 1:  (D/tD) \otimes_R \widehat \bfO_{R,N} \simeq D.\] 
As a consequence, there exists an isomorphism of regular connections
\[\oplus_{n\in \bZ}P_n\{n\}\cong D\]
where $P_n$ is finite projective over $\widehat \bfO_{R,N}$ for each $n$.
\end{lemma}
\begin{proof}
    By Proposition \ref{prop:eigen-decomposition for strongly HT}, both $tD$ and $D/tD$ are strongly Hodge--Tate (as they are both killed by the simple polynomial $P(\phi)$ there). Thus
\[ \oplus_{n \in \bZ} (tD)^{\phi=n} =tD \]
\[ \oplus_{n \in \bZ} (D/tD)^{\phi=n} =D/tD \]
which then implies
\[ (D/tD)^{\phi=n} =D^{\phi=n}/(tD)^{\phi=n} \]
As $D/tD$ and hence each $(D/tD)^{\phi=n} $ is projective over $R$, one can define a section map $s_n: (D/tD)^{\phi=n} \to D^{\phi=n}$. Putting these together, one obtains  a desired section map:
\[s=\oplus_{n\in \bZ} s_n: D/tD = \oplus_{n \in \bZ} (D/tD)^{\phi=n}  \to \oplus_{n \in \bZ} (D)^{\phi=n} =D. \]
Finally, note the induced map $s\otimes 1$ is an isomorphism by Nakayama's Lemma (as $\widehat \bfO_{R,N}$ is Noetherian, and $D$ is finite projective).
\end{proof}

  \begin{lem}\label{lem:splitting}
      Let $(D,\phi)$ be an adaptable strongly Hodge--Tate torsion regular connection with torsion depth ${\rm dp}(D) = N$. Let $Q$ be a sub-connection of $D$ which is finite projective over $\widehat \bfO_{R,N}$. Suppose that $D$ admits a decomposition
      \[D = Q\oplus P\]
      of $\widehat \bfO_R$-modules such that $P$ is also adaptable. Then there exists an adaptable sub-connection $Q^{\perp}$ of $D$ such that $D = Q\oplus Q^{\perp}$.
  \end{lem}
  \begin{proof}
      Now, we are going to prove the result by induction on $N$.
      When $N=1$, note that
      \[D = \oplus_{n\in\bZ}D^{\phi = n},~Q = \oplus_{n\in\bZ}Q^{\phi = n},~\text{and }P\cong D/Q = \oplus_{n\in\bZ}(D^{\phi=n}/Q^{\phi = n}).\]
      Since $P$ is finite projective over $R$, so is $D^{\phi=n}/Q^{\phi = n}$. Thus $Q^{\phi = n}$ admits a finite projective complement, namely $M_n$, in $D^{\phi = n}$ such that
      \[D^{\phi = n} = Q^{\phi = n}\oplus M_n.\]
      We see that 
      \[(Q^\perp:=\oplus_{n\in \bZ}M_n,\phi:=\oplus_{n\in\bZ} n\cdot\id_{M_n})\]
      defines a sub-connection of $D$ such that $D = Q\oplus Q^{\perp}$ as desired.

      In general, as $P$ is adaptable, it is of the form
      \[P = P_N\oplus \cdots \oplus P_1,\]
      where $P_i$ is finite projective over $\widehat \bfO_{R,i}$. 
      
      \textbf{Case $1$: $P_N = 0$.} Consider the sub-connection $D[t^{N-1}] \subset D$. As $D = Q\oplus P$, we have 
      \[D[t^{N-1}] = tQ\oplus P.\] 
      As ${\rm dp}(D[t^{N-1}]) = N-1<N={\rm dp}(D)$, by inductive hypothesis, there exists a sub-connection $Q^\perp\subset D[t^{N-1}]\subset D$ such that 
      \[D[t^{N-1}] = tQ\oplus Q^\perp.\]
      Using this, it is easy to see that $Q^\perp\cong P$ is adaptable such that $D = Q\oplus Q^\perp$.

      \textbf{Case $2$: $P_N \neq 0$.} In this case, consider the sub-connection $D^\prime:=Q+D[t^{N-1}]\subset D$ whose underlying $R$-module is
      \[D^\prime= Q\oplus tP_N\oplus P_{N-1}\oplus \cdots\oplus P_1\]
      and thus adaptable. Then we have $D^{\prime}[t^{N-1}] = D[t^{N-1}]$ and $Q/tQ = D^\prime/D[t^{N-1}]$. 
     Denote the complement of $(D[t^{N-1}])^{\phi=n}$ in $(D^{\prime})^{\phi = n}$ by $M_n^{\prime}$. Then it is finite projective over $R$ so that 
     \[(D^{\prime})^{\phi = n} = (D[t^{N-1}])^{\phi=n}\oplus M_n^{\prime}.\]
      By Lemma \ref{lem:special case}, we see that
     \[Q = \oplus_{n\in \bZ}(M_n^\prime\otimes_R\widehat \bfO_{R,N})\{n\}\subset D^\prime.\]
      Note that $D/D^\prime = P_N/tP_N$ is finite projective over $R$.
      Let $M_n$ be the complement of $(D^{\prime})^{\phi = n}$ in $D^{\phi = n}$ and put $Q^\perp_N:= \oplus_{n\in \bZ}(M_n\otimes_R\widehat \bfO_{R,N}\big)\{n\}$. Then $Q_N^\perp$ is finite projective over $\widehat \bfO_{R,N}$.
      By construction, we have 
      \[D = D[t^{N-1}]\oplus(\oplus_{n\in\bZ}(M_n\oplus M_n^\prime)).\]
      The it follows from Lemma \ref{lem:direct summand} that
      \[D = Q\oplus Q_N^\perp\oplus P_{N-1}\oplus\cdots\oplus P_1.\]
      By what we have proved in the first case, there exists a sub-connection $Q^{\perp}_{\leq N-1}\subset D$ such that
      \[D =  Q\oplus Q_N^{\perp}\oplus Q^{\perp}_{\leq N-1}.\]
      Then $Q^{\perp}:= Q_N^{\perp}\oplus Q^{\perp}_{\leq N-1}$ is the desired complement of $Q$.
  \end{proof}
  \begin{lem}\label{lem:depth decomposition}
      Let $D$ be an adaptable strongly Hodge--Tate torsion connection with depth ${\rm dp}(D) = N$. Then there are sub-connections $Q_1,\dots,Q_N$, which are finite projective over $\widehat \bfO_{R,1},\dots,\widehat \bfO_{R,N}$ respectively, such that 
      \[D = Q_1\oplus\cdots\oplus Q_N.\]
  \end{lem}
  \begin{proof}
      We will prove the result by induction on $N$. 
      The case for $N = 1$ is trivial.
      For general $N$, let $M_n$ be the complement of $(D[t^{N-1}])^{\phi = n}$ in $D^{\phi = n}$, so it is finite projective over $R$.
      Put 
      \[Q_N:=\oplus_{n\in\bZ}(M_n\otimes_R\widehat \bfO_{R,N})\{n\},\]
      then by Lemma \ref{lem:direct summand} and Lemma \ref{lem:splitting}, $Q_N$ defines a sub-connection of $D$ such that $D$ admits a decomposition
      \[D = Q_N\oplus Q^{\perp}\]
      where $Q^\perp\subset D[t^{N-1}]$ is also a sub-connection. Then one can conclude by inductive hypothesis.
  \end{proof}
  \begin{prop}\label{prop:structure of torsion sHT}
      Let $D$ be an adaptable strongly Hodge--Tate torsion regular connection. Then there is an isomorphism
      \[D \cong \oplus_{i=1}^rP_i\{n_i\},\]
      where $(N_i,n_i)\in \bZ_{\geq 1}\times\bZ$ are distinct and $P_i$ is finite projective over $\widehat \bfO_{R,N_i}$.
  \end{prop}
  \begin{proof}
      This follows from Lemmas \ref{lem:depth decomposition} and \ref{lem:special case} directly.
  \end{proof}

  Now, we are able to give a full classification of adaptable strongly Hodge--Tate regular connections.
  \begin{thm}\label{thm:structure of sHT}
      Let $D$ be an adaptable strongly Hodge--Tate regular connection. Then there is an isomorphism
      \[D \cong (\oplus_{i=1}^rP_i\{n_i\})\oplus(\oplus_{j=1}^sQ_j\{m_j\}),\]
      where $(N_i,n_i)\in \bZ_{\geq 1}\times\bZ$, $m_j\in \bZ$ are distinct, $P_i$ is finite projective over $\widehat \bfO_{R,N_i}$, and $Q_j$ is finite projective over $\widehat \bfO_R$.
  \end{thm}
  \begin{proof}
      Denote by $D_{\tor}$ the $t^\infty$-torsion part of $D$. Then it is an  adaptable strongly Hodge--Tate torsion regular connection. Applying Proposition \ref{prop:structure of torsion sHT} to $D_\tor$, we get $N_i\geq 1$, $n_i\in\bZ$ and finite projective $\widehat \bfO_{R,N_i}$-module $P_i$ such that
      \[D_{\tor} = \oplus_{i=1}^rP_i\{n_i\}.\]
      Note that $N:=\max\{N_i\mid 1\leq i\leq r\} = {\rm dp}(D_\tor)$. Then for any $l\geq 1$, the composite
      \[D_\tor\to D\to D/t^{N+l}D\]
      is injective. Moreover, we have
      \[r_\infty(D) = r_{N+l}(D/t^{N+l}D)\text{ (cf. Definition \ref{dfn:adaptable}).}\]
      By Proposition \ref{prop:structure of torsion sHT}, we get distinct $m_{j,l}$'s and finite projective $\widehat \bfO_{R,N+l}$-module $Q_{j,l}$ such that
      \[\oplus_{j=1}^sQ_{j,l}\{m_{j,l}\}\subset D/t^{N+l}D\]
      is a direct summand of $D/t^{N+l}D$. Thus, we get a morphism of regular connections
      \[D_\tor\oplus (\oplus_{j=1}^sQ_{j,l}\{m_{j,l}\})\to D/t^{N+l}D,\]
      which is an isomorphism by Lemma \ref{lem:direct summand}. Letting $l$ vary, it is easy to see that for any $l\geq 1$,
      \[m_{j,l} = m_{j,l+1} \text{ and }Q_{j,l}\cong Q_{j,l+1}/t^{N+l}Q_{j,l+1}.\]
      Put $m_j:=m_{j,1}$ and $Q_j:=\varprojlim_lQ_{j,l}$. Then we see that $Q_j$ is finite projective over $\widehat \bfO_R$ such that
      \[D = \varprojlim_lD/t^{N+l}D = \varprojlim_l(D_\tor\oplus(\oplus_{j=1}^sQ_{j,l}\{m_j\})) = D_\tor\oplus(\oplus_{j=1}^sQ_j\{m_j\}) = (\oplus_{i=1}^rP_i\{n_i\})\oplus(\oplus_{j=1}^sQ_j\{m_j\}),\]
      which completes the proof.
  \end{proof}

  \begin{rmk}
      When $R = K$, Theorem \ref{thm:structure of sHT} was already obtained by Songjun Chen in his undergraduate thesis at Fudan University.
  \end{rmk}

  \begin{cor}\label{cor:full rank for sHT}
      Let $D$ be an adaptable strongly Hodge--Tate regular connection. Then $D^{\phi = 0}$ is a finite projective $R$-module with rank $\rk_R(D^{\phi = 0})\leq r(D)$. Moreover, the following assertions are equivalent:

      \begin{enumerate}
          \item[(1)] $\rk_R(D^{\phi = 0}) = r(D)$.

          \item[(2)] There exists an isomorphism of $R$-modules $D^{\phi = 0}\cong D/tD$.

          \item[(3)] We have $\calE(D)\leq 0$ and $\calE(D[t])\geq 0$.
      \end{enumerate}
  \end{cor}
  \begin{proof}
      This follows from Theorem \ref{thm:structure of sHT} directly.
  \end{proof}

\section{Arithmetic Riemann--Hilbert correspondence}\label{sec:arithmetic RH}
  
  We give a quick review of arithmetic $p$-adic Riemann--Hilbert correspondence established in \cite{GMWdRrel} (cf. Theorem \ref{thm:GMW-Riemann-Hilbert}).

  Let $K$ be a complete discrete valuation field of mixed characteristic $(0,p)$ with the ring of integers $\calO_K$ and the residue field $\kappa$ that is assumed to be perfect. Denote by $K_n:=K(\zeta_{p_n})$ and $K_\infty:=\cup_{n\geq 0}K_n$, where $\zeta_{p_n}$ is the primitive $p^n$-th root of unity. Put $\Gamma_K:=\Gal(K_\infty/K)$.  Let $X$ be a smooth rigid variety over $K$ of dimension $d$.
  
  \begin{notation} 
  In \cite{Sch13,Sch16}, Scholze introduced a period sheaf  with connection 
  \[(\calO\bB_{\dR}^+,\rd:\calO\bB_{\dR}^+\to \calO\bB_{\dR}^+\otimes_{\calO_X}\Omega^1_X)\]
  on $X_v$ such that the corresponding Poincar\'e's Lemma holds; that is, the following sequence is exact:
  \begin{equation}\label{equ:Poincare-Scholze}
      0\to \bB_{\dR}^+\to \calO\bB_{\dR}^+\xrightarrow{\rd}\calO\bB_{\dR}^+\otimes_{\calO_X}\Omega^1_X\to \cdots\to \calO\bB_{\dR}^+\otimes_{\calO_X}\Omega^d_X\to 0.
  \end{equation}
  There exists a natural projection $\theta:\calO\bB_{\dR}^+\to \widehat \calO_X$ of sheaves of rings so that $\calO\bB_{\dR}^+$ admits the $\Ker(\theta)$-adic filtration. Denote by $t$ the Fontaine's $p$-adic analogue of $2\pi\sqrt{-1}$, then $t\in \Ker(\theta)$. Put 
  \[\calO\bB_{\dR,{\rm Sch}}:= \calO\bB_{\dR}^+[\frac1t]\]
  and equip it with the filtration
  \[\Fil^n\calO\bB_{\dR,{{\rm Sch}}}:=\sum_{i+j = n}t^i\Fil^j\calO\bB_{\dR}^+.\]
  Then we get a connection $\rd:\calO\bB_{\dR,{\rm Sch}}\to \calO\bB_{\dR,{\rm Sch}}\otimes_{\calO_X}\Omega^1_X$ satisfying the Griffiths transversality such that the sequence \eqref{equ:Poincare-Scholze} is still exact after inverting $t$. Using this, Scholze proved a Riemann--Hilbert correspondence for $\bB_{\dR}^+$-local systems that is \emph{$\calO\bB_{\dR,{\rm Sch}}$-admissible} in the sense it is associated to an integrable connection on $X_{\et}$ with respect to $\calO\bB_{\dR,{\rm Sch}}$ (cf. Definition \ref{dfn:dR-Scholze}).
  \end{notation}

  \begin{notation}
  As mentioned in \cite[Rem. 2.2.11]{DLLZ}, unlike the classical period ring $\bfB_{\dR}$, the period sheaf $\calO\bB_{\dR,{\rm Sch}}$ is not complete with respect to its filtration, i.e., the $t$-adic filtration. Denote by $\calO\bB_{\dR, {\rm LZ}}$
  the completion of $\calO\bB_{\dR,{\rm Sch}}$ with the induced filtration; in particular, $\calO\bB_{\dR}^{[0,+\infty]}:= \Fil^0\calO\bB_{\dR, {\rm LZ}}$ is the $t$-adic completion of $\Fil^0\calO\bB_{\dR, {\rm Sch}}$ and we have the following exact sequence:
  \begin{equation}\label{equ:Poincare-LZ}
      0\to \bB_{\dR}^+\to \calO\bB_{\dR}^{[0,+\infty]}\xrightarrow{\rd}\calO\bB_{\dR}^{[0,+\infty]}\otimes_{\calO_X}\Omega^1_X(-1)\to \cdots\to \calO\bB_{\dR}^{[0,+\infty]}\otimes_{\calO_X}\Omega^d_X(-d)\to 0.
  \end{equation}
  Modulo $t$, we have
  \[\calO\bC:=\calO\bB_{\dR}^{[0,+\infty]}/t\calO\bB_{\dR}^{[0,+\infty]} = \Gr^0\calO\bB_{\dR,{\rm LZ}} = \Gr^0\calO\bB_{\dR,{\rm Sch}}\]
  and $\rd$ induces a Higgs field 
  \[\Theta:\calO\bC\to\calO\bC\otimes_{\calO_X}\Omega^1_X(-1)\]
  such that the following sequence is exact:
  \[0\to \widehat \calO_X\to \calO\bC\xrightarrow{\Theta}\calO\bC\otimes_{\calO_X}\Omega^1_X(-1)\to \cdots\to \calO\bC\otimes_{\calO_X}\Omega^d_X(-d)\to 0.\]
  \end{notation}

  \begin{exam}\label{exam:local description}
      Suppose that $X = \Spa(R,R^+)$ is small affine in the sense that it admits a toric chart; that is, an \'etale morphism 
      \[\Box:X\to \bG_m^d = \Spa(K\langle T_1^{\pm 1},\dots,T_d^{\pm 1}\rangle,\calO_K\langle T_1^{\pm 1},\dots,T_d^{\pm 1}\rangle).\]
      Consider the pro-finite-\'etale Galois covering
      \[\widehat \bG_{m,\infty}^d = \Spa(\widehat K_\infty\langle T_1^{\pm 1/p^\infty},\dots,T_d^{\pm 1/p^\infty}\rangle,\calO_{\widehat K_\infty}\langle T_1^{\pm 1/p^\infty},\dots,T_d^{\pm 1/p^\infty}\rangle)\to \bG_m^d\]
      with Galois group $\Gamma$ that fits into the following short exact sequence
      \[0\to \Gamma_{\geo}\to \Gamma\to \Gamma_K\to 1.\]
      Here, $\Gamma_{\geo}$ is the Galois group corresponding to the pro-finite-\'etale covering 
      \[\widehat \bG_{m,K_\infty}^d\to \widehat \bG_{m,K_\infty}^d= \Spa(\widehat K_\infty\langle T_1^{\pm 1},\dots,T_d^{\pm 1}\rangle,\calO_{\widehat K_\infty}\langle T_1^{\pm 1},\dots,T_d^{\pm 1}\rangle).\]
      For any $1\leq i\leq d$, denote by $\gamma_i\in \Gamma_{\geo}$ the element such that for any $1\leq j\leq d$ and any $n\geq 1$
      \[\gamma_i(T_j^{1/p^n}) = \zeta_{p^n}^{\delta_{ij}}T_j^{1/p^n},\]
      then we have 
      \[\Gamma_{\geo} = \oplus_{i=1}^d\Zp\gamma_i \text{ and }\Gamma = \Gamma_{\geo}\rtimes\Gamma_K\]
      such that for any $\sigma\in \Gamma_K$, 
      \[\sigma\gamma_i\sigma^{-1} = \gamma_i^{\chi(\sigma)},~\forall 1\leq i\leq d.\]
      Denote by $X_{\infty} = \Spa(\widehat R_\infty,\widehat R_\infty^+)\to X_{\widehat K_\infty}\to X$ the pull back of $\widehat \bG_{m,\infty}^d\to \widehat \bG_{m,K_\infty}^d\to \bG_m^d$ along $\Box:X\to \bG_m^d$. Then we have the following isomorphisms of sheaves of $\bB_{\dR}^+$-algebras on $X_v/X_\infty$:
      \begin{itemize}
          \item $ \calO\bB_{\dR}^+\cong\bB_{\dR}^+[[V_1,\dots,V_d]]$, where the latter denotes the ring of formal power series freely generated over $\bB_{\dR}^+$ by $V_i = \log\frac{[T_i^\flat]}{T_i}$ for any $1\leq i\leq d$. See \cite[Prop. 6.10]{Sch13}.

          \item $\calO\bB_{\dR}^{[0,+\infty]} \cong \bB_{\dR}^+\langle W_1,\dots, W_d\rangle$, where the latter denotes the $t$-adic completion of the ring of polynomials freely generated over $\bB_{\dR}^+$ by $W_i=\frac{V_i}{t} = \frac{1}{t}\log\frac{[T_i^\flat]}{T_i}$. As a consequence, we have $\calO\bC\cong \widehat \calO_X[W_1,\dots,W_d]$. See \cite[Cor. 2.3.17]{DLLZ}.
      \end{itemize}
      In above, $[T_i^\flat]\in \bB_{\dR}^+(X_\infty)$ with $T_i^\flat = (T_i,T_i^{1/p},T_i^{1/p^2},\dots)\in \widehat R_\infty^{\flat+}$ such that
      \[\gamma_j(V_i) = V_i+\delta_{ij}t\text{ and }\gamma_j(W_i) = W_i+\delta_{ij}\]
      for any $1\leq i,j\leq d$.
  \end{exam}

  For any $n\geq 1$, put $\bB_{\dR,n}^+:=\bB_{\dR}^+/t^n\bB_{\dR}^+$ and put $\bB_{\dR,\infty}^+:=\bB_{\dR}^+$ for convenience.
  Using $\calO\bB_{\dR}^{[0,+\infty]}$ and following the strategy in \cite{LZ17}, one can prove the following arithmetic Riemann--Hilbert correspondence.
  \begin{thm}[\emph{\cite[Th. 9.7]{GMWdRrel}}]\label{thm:GMW-Riemann-Hilbert}
      Let $X$ be a quasi-compact smooth rigid analytic variety over $K$ and $\nu:X_v\to X_{C,\et}$ be the natural morphism of sites. Then for any $n\in \bN\cup\{\infty\}$, the functor
      \[\bV\mapsto (\calM(\bV),\nabla_{\calM(\bV)}):=\nu_*(\bV\otimes_{\bB_{\dR}^+}\calO\bB_{\dR}^{[0,\infty]},\id_{\bV}\otimes\rd)\]
      induces an equivalence
      \[\Vect(X_v,\bB_{\dR,n}^+)\xrightarrow{\simeq}\MIC^{G_K}_t(\calX_n)\]
      from the category $\Vect(X_v,\bB_{\dR,n}^+)$ of $\bB_{\dR,n}^+$-local systems on $X_v$ to the category $\MIC^{G_K}_t(\calX_n)$ of $G_K$-equivariant $t$-connections on $\calX_n$ that is compatible with tensor products, duals and cohomologies, where $\calX_n$ denotes the ringed space 
      \[(X_{C,\et},\calO_{X_C,\bfB_{\dR}^+,n}:=\calO_X\widehat \otimes_K\bfB_{\dR,n}^+)\]
      as in \cite[Not. 2.9]{GMWdRrel}.
  \end{thm}
  Here are two remarks that will be used later.
  \begin{rmk}\label{rmk:torsionfree case}
      Suppose that $n = \infty$ in Theorem \ref{thm:GMW-Riemann-Hilbert}. Put $\calX^+:=\calX_\infty$ and $\calX:=\calX[\frac1t] = (X_{C,\et},\calO_{\calX}[\frac1t])$. Then the functor
      \[\begin{split}&(\calM,\nabla_{\calM}:\calM\to \calM\otimes_{\calO_{\calX^+}}\Omega^1_{\calX^+}(-1))\\
      \mapsto &(\calE:=\calM[\frac1t],\nabla_{\calE}:\calE\xrightarrow{\nabla_{\calM}} \calE\otimes_{\calO_{\calX^+}}\Omega^1_{\calX^+}(-1) = \calE\otimes_{\calO_{\calX}}\Omega^1_{\calX},\{\Fil^n\calE:=t^n\calM\}_{n\in \bZ})\end{split}\]
      defines a fully faithful functor
      \[\MIC^{G_K}_t(\calX^+)\to \MIC^{G_K}_{\Fil}(\calX)\]
      from the category of $G_K$-equivariant $t$-connections on $\calX^+$ to the category of $G_K$-equivariant filtered integral connections satisfying the Griffiths transversality. Its essential image consists of objects $(\calE,\nabla_{\calE},\{\Fil^n\calE\}_{n\in\bZ})$ such that $\Fil^0\calE$ is locally finite free over $\calO_{\calX^+}$ and $\Fil^n\calE = t^n\Fil^0\calE$ for any $n\in\bZ$. See \cite[Rem. 9.3]{GMWdRrel} and \cite[Rem. 3.2]{LZ17} for relevant discussion.
  \end{rmk}
  \begin{rmk}\label{rmk:mod t case}
      Suppose that $n = 1$ in Theorem \ref{thm:GMW-Riemann-Hilbert} then we get the arithmetic Simpson correspondence in \cite[Th. 3.3]{MWJEMS}. Namely, the functor
      \[\bV\mapsto(\calM(\bV),\theta_{\calM(\bV)}):=\nu_*(\bV\otimes_{\widehat \calO_X}\calO\bC,\id_{\bV}\otimes\Theta)\]
      induces an equivalence from the category $\Vect(X_v,\widehat \calO_X)$ of $v$-bundles on $X_v$ to the category of $G_K$-equivariant Higgs bundles on $X_{C,\et}$ that is compatible with tensor products, duals and cohomologies.
  \end{rmk}

  Now, define 
  \[\calO\bB_{\rm HT}:=\Gr\calO\bB_{\dR,{\rm Sch}} = \Gr\calO\bB_{\dR,{\rm LZ}}.\]
  Then we have $\calO\bB_{\rm HT} = \calO\bC[t^{\pm 1}]$ and it is equipped with a Higgs field 
  \[\Theta:\calO\bB_{\rm HT} \to \calO\bB_{\rm HT}\otimes_{\calO_X}\Omega_X^1 = \calO\bB_{\rm HT}\otimes_{\calO_X}\Omega_X^1(-1)\]
  compatible with that on $\calO\bC$. For any $v$-bundle $\bV$ with the associated $G_K$-equivariant Higgs bundle $(\calM(\bV),\theta_{\calM(\bV)})$, define
  \[\calM(\bV)[t^{\pm 1}]:=\nu_*(\bV\otimes_{\widehat \calO_X}\calO\bB_{\rH\rT}).\]
  Then we have 
  \[\calM(\bV)[t^{\pm 1}] = \oplus_{n\in\bZ}\calM(\bV)(n) = \calM(\bV)\otimes_C\bfB_{\rH\rT}.\]
  \begin{defn}\label{dfn:dR-LZ}
      Keep notations as above. Let $\lambda:X_{C,\et}\to X_\et$ be the morphism of sites.
      \begin{enumerate}
          \item Let $\bV\in \Vect(X_v,\bB_{\dR}^+)$ be a $\bB_{\dR}^+$-local system with associated $G_K$-equivariant filtered integrable connection $\calE(\bV),\nabla_{\calE(\bV)}$ (cf. Remark \ref{rmk:torsionfree case}). Then 
          \[(\rD_{\dR}(\bV),\nabla_{\rD_{\dR}(\bV)}):=(\lambda_\ast(\calE(\bV),\nabla_{\calE}))^{G_K}\]
          defines an integrable connection with filtration on $X_\et$. We say that $\bV$ is \emph{de Rham} if $\rk(\rD_{\dR}(\bV)) = \rk(\calE(\bV))$ (and thus $ = \rk(\bV)$). and in this case, by \cite[Cor. 3.12 and Th. 3.8(iii)]{LZ17} and \cite[Rem. 2.2.11]{DLLZ}, we have an isomorphism
          \[\bD_{\dR}(\bV)\otimes_{\calO_X}\calO\bB_{\dR,{\rm LZ}}\cong \bV\otimes_{\bB_{\dR}^+}\calO\bB_{\dR,{\rm LZ}}\]
          which is compatible with filtrations and connections.

          \item Let $\bV\in \Vect(X_v,\widehat \calO_X)$ be a $v$-bundle with associated $G_K$-equivariant Higgs bundle $(\calM(\bV),\theta_{\calM(\bV)})$ (cf. Remark \ref{rmk:mod t case}). Then 
          \[(\rD_{\rm HT}(\bV),\theta_{\rD_{\rm HT}(\bV)}):=(\lambda_\ast(\calM(\bV)[t^{\pm 1}],\theta_{\calM(\bV)}))^{G_K}\]
          defines a Higgs module on $X_\et$. We say that $\bV$ is \emph{Hodge--Tate} if $\rD_{\rm HT}(\bV)$ is a vector bundle such that $\rk(\rD_{\rm HT}(\bV)) = \rk(\calM(\bV))$ (and thus $ = \rk(\bV)$).
      \end{enumerate}
  \end{defn}
  \begin{rmk}
      It may be well-known to experts that a $\bB_{\dR}^+$-local system is $\calO\bB_{\dR,{\rm Sch}}$-admissible if and only if it is de Rham. Since we can not find any reference, we will give a proof for this fact in Appendix.
  \end{rmk}

\section{Sen theory in family}\label{sec:Sen theory}

In this section, we recall the arithmetic Sen theory in families. In particular, we will characterize the de Rhamness and Hodge--Tateness for $\bB_{\dR}^+$-local systems in terms of the its associated Sen operator.

 Let $K$ be a complete discrete valuation field of mixed characteristic $(0,p)$ with the ring of integers $\calO_K$ and the residue field $\kappa$ that is assumed to be perfect. Denote by $K_n:=K(\zeta_{p_n})$ and $K_\infty:=\cup_{n\geq 0}K_n$, where $\zeta_{p_n}$ is the primitive $p^n$-th root of unity. Put $\Gamma_K:=\Gal(K_\infty/K)$.  Let $X$ be a \emph{quasi-compact} smooth rigid variety over $K$ of dimension $d$. We aim to elaborate works in \cite[\S 2]{Shi18}, \cite[\S3]{Pet23} and \cite[\S12-\S15]{GMWdRrel}. For any $n\geq 1$, denote by $X_{\widehat \bfO_{K_\infty,n}}$ the ringed space 
 \[(X_\et,\calO_{X_{\widehat \bfO_{K_\infty,n}}}:=\calO_X\otimes_K\widehat \bfO_{K_\infty,n}).\]
 and for convenience, define
 \[X_{\widehat \bfO_{K_\infty,\infty}}=(X_\et,\calO_{X_{\widehat \bfO_{K_\infty,\infty}}}:=\calO_X\widehat \otimes_K\widehat \bfO_{K_\infty}:=\varprojlim (\calO_X\otimes_K\widehat \bfO_{K_\infty,n})).\]
 For simplicity, we will also write $X_{\widehat \bfO_{K_\infty}}$ instead of $X_{\widehat \bfO_{K_\infty,\infty}}$ for short. Define
 \[X_{\widehat \bfO_{K_\infty}[\frac{1}{t}]}:=(X_\et,\calO_{X_{\bfO_{\widehat K_\infty}}}[\frac1t]).\]
 \begin{construction}\label{construction:decompletion}
     For any $n\geq 1$, we assign to any $G_K$-equivariant vector bundle $\calE$ on $\calX_n$ a $\Gamma_K$-equivariant vector bundle $\rD_{\rm Sen}(\calE)$ on $X_{\widehat \bfO_{K_\infty,n}}$ by letting
     \[\rD_{\rm Sen}(\calE)(U):= \big(\calE(U_C)^{G_{K_\infty}}\big)^{\Gamma_K\text{-la}}\]
     for any affinoid $U = \Spa(R,R^+)\in X_\et$. Then we have
     \[\rD_{\rm Sen}(\calE)\otimes_{\calO_{X_{\widehat \bfO_{K_\infty,n}}}}\calO_{\calX_n} = \calE .\]
     Since the $\Gamma_K$-action on $\rD_{\rm Sen}(\calE)$ is locally analytic, by considering the associated action of Lie algebra of $\Gamma_K$, we get an arithmetic Sen operator
     \[\phi_{\calE}: \rD_{\rm Sen}(\calE)\to \rD_{\rm Sen}(\calE)\]
     commuting with the action of $\Gamma_K$ such that for any $f\in \widehat \bfO_{K_\infty}$ and any local section $x\in \rD_{\rm Sen}(\calE)$,
     \[\phi_{\calE}(fx) = t\partial_t(f)x+f\phi_{\calE}(x)\text{ (cf. \cite[Prop. 3.4]{Pet23})}.\]
     Moreover, by \cite[Th. 12.4 and Th. 13.1]{GMWdRrel} we have the following quasi-isomorphisms 
     \[\rR\Gamma(G_K,\rR\Gamma(\calX_n,\calE))\otimes_KK_\infty\simeq \rR\Gamma(\phi_{\calE},\rR\Gamma(X_{\widehat \bfO_{K_\infty,n}},\rD_{\rm Sen}(\calE)))\simeq \rR\Gamma(\Gamma_K,\rR\Gamma(X_{\widehat \bfO_{K_\infty,n}},\rD_{\rm Sen}(\calE)))\otimes_KK_\infty.\]
     In particular, we have
     \[\rR\Gamma(G_K,\rR\Gamma(\calX_n,\calE))\simeq\rR\Gamma(\Gamma_K,\rR\Gamma(X_{\widehat \bfO_{K_\infty,n}},\rD_{\rm Sen}(\calE))),\]
     yielding that the functor
     \begin{equation}\label{equ:Dsen}
         \rD_{\rm Sen}:\Vect^{G_K}(\calX_n)\to \Vect^{\Gamma_K}(X_{\widehat \bfO_{K_\infty,n}})
     \end{equation}
     is an equivalence from the category $\Vect^{G_K}(\calX_n)$ of $G_K$-equivariant vector bundles on $\calX_n$ to the category of $\Gamma_K$-equivariant vector bundles on $X_{\widehat \bfO_{K_\infty,n}}$ that is compatible with tensor products, duals and cohomologies.  

     When $n = \infty$, for any $\calE\in \Vect^{G_K}(\calX_\infty)$, define 
     \[\rD_{\rm Sen}(\calE):=\varprojlim_n\rD_{\rm Sen}(\calE/t^n\calE).\]
     Since
     \[\Vect^{G_K}(\calX_\infty) = \varprojlim_n\Vect^{G_K}(\calX_n) \text{ and } \Vect^{\Gamma_K}(X_{\widehat \bfO_{K_\infty}}) = \varprojlim_n\Vect^{\Gamma_K}(X_{\widehat \bfO_{K_\infty,n}}),\]
     we see that \eqref{equ:Dsen} is also an equivalence, which is compatible with tensor products, duals and cohomologies, for $n = \infty$.
 \end{construction}
 \begin{lem}\label{lem:Dsen}
     Let $1\leq n\leq \infty$. Then the functor $\rD_{\rm Sen}:\Vect^{G_K}(\calX_n)\to \Vect^{\Gamma_K}(X_{\widehat \bfO_{K_\infty,n}})$ induces an equivalence 
     \[\rD_{\rm Sen}: \MIC_t^{G_K}(\calX_n)\to \MIC_t^{\Gamma_K}(X_{\widehat \bfO_{K_\infty,n}})\]
     from the category of $G_K$-equivariant $t$-connections on $\calX_n$ to the category of $\Gamma_K$-equivariant $t$-connections on $X_{\widehat \bfO_{K_\infty,n}}$ that is compatible with tensor products, duals and cohomologies.
 \end{lem}
 \begin{proof}
     It suffices to show that $\rD_{\rm Sen}$ is well-defined:
     For any $(\calE,\nabla_{\calE}:\calE\to \calE\otimes_{\calO_X}\Omega^1_X(-1))\in \MIC_t^{G_K}(\calX_n)$, since $\nabla_{\calE}$ is $G_K$-equivariant, it induces a $\Gamma_K$-equivariant $t$-connection
     \[\nabla:(\calE)^{G_{K_\infty}}\to (\calE\otimes_{\calO_X}\Omega^1_X(-1)))^{G_{K_\infty}} = (\calE)^{G_{K_\infty}}\otimes_{\calO_X}\Omega^1_X(-1),\]
     which preserves $\Gamma_K$-locally analytic vectors. So we get a $\Gamma_K$-equivariant $t$-connection
     \[\nabla_{\rD_{\rm Sen}(\calE)}:\rD_{\rm Sen}(\calE)\to \rD_{\rm Sen}(\calE)\otimes_{\calO_X}\Omega^1_X(-1)\]
     as desired. The rest is obvious by construction.
 \end{proof}
 \begin{construction}\label{construction:decompleted RH}
     Combining Theorem \ref{thm:GMW-Riemann-Hilbert} with Lemma \ref{lem:Dsen}, we obtain an equivalence of categories
     \[\rD_{\rm Sen}:\Vect(X_v,\bB_{\dR,n}^+)\to \MIC^{\Gamma_K}_t(X_{\widehat \bfO_{K_\infty,n}})\]
     that is compatible with tensor products, duals and cohomologies.
     For any $\bV\in \Vect(X_v,\bB_{\dR,n}^+)$, denote by $\phi_\bV$ the associated arithmetic Sen operator on $\rD_{\rm Sen}(\bV)$, then $(\rD_{\rm Sen}(\bV),\nabla_{\rD_{\rm Sen}(\bV)},\phi_{\bV})$ defines an enhanced connection on $X_{\widehat \bfO_{K_\infty,n}}$. 
     Here, by an enhanced connection, we mean a triple $(\calD,\nabla_{\calD},\phi_{\calD})$ consisting of a $t$-connection $(\calD,\nabla_{\calD})$ on $X_{\widehat \bfO_{K_\infty,n}}$ together with an $\calO_X$-linear morphism $\phi_{\calD}:\calD\to\calD$ such that for any local sections $f\in \calO_{X_{\widehat \bfO_{K_\infty,n}}}$ and $x\in \calD$, 
     \[\phi_{\calD}(fx) = t\partial_t(f)x+f\phi_{\calD}(x)\]
     and that the following diagram commutes:
     \begin{equation}\label{equ:phi commute with nabla}
         \begin{tikzcd}
             \calD \arrow[d, "\phi_{\calD}"] \arrow[r, "\nabla_{\calD}"] & \calD\otimes_{\calO_X}\Omega^1_X(-1) \arrow[d, "\phi_{\calD}-\id"] \arrow[r, "\nabla_{\calD}"] & \cdots \arrow[r, "\nabla_{\calD}"] & \calD\otimes_{\calO_X}\Omega^d_X(-d) \arrow[d, "\phi_{\calD}-d\cdot\id"] \\
             \calD \arrow[r, "\nabla_{\calD}"] & \calD\otimes_{\calO_X}\Omega^1_X(-1) \arrow[r, "\nabla_{\calD}"]  & \cdots \arrow[r, "\nabla_{\calD}"] & \calD\otimes_{\calO_X}\Omega^d_X(-d) .
         \end{tikzcd}
     \end{equation}
     See \cite[Cons. 13.2 and Prop. 13.3]{GMWdRrel} for relative discussion.
 \end{construction}
 \begin{rmk}\label{rmk:torsionfree case-Sen}
     Suppose that $n = \infty$. Then the functor
     \[\bV\mapsto (\rD_{\rm Sen}(\bV)[\frac 1t],\nabla_{\rD_{\rm Sen}(\bV)}:\rD_{\rm Sen}(\bV)[\frac 1t]\to \rD_{\rm Sen}(\bV)[\frac 1t]\otimes_{\calO_X}\Omega^1_X,\{\Fil^n(\rD_{\rm Sen}(\bV)[\frac 1t]) = t^n\rD_{\rm Sen}(\bV)\}_{n\in \bZ})\]
     defines a fully faithful functor
     \[\Vect(X_v,\bB_{\dR}^+)\to \MIC^{\Gamma_K}_{\Fil}(X_{\widehat \bfO_{K_\infty}[\frac1t]})\]
     from the category of $\bB_{\dR}^+$-local systems on $X_v$ to the category of $\Gamma_K$-equivariant filtered integrable connections satisfying the Griffiths transversality. Its essential image consists of objects $(\calD,\nabla_\calD,\{\Fil^n\calD\}_{n\in\bZ})$ such that $\Fil^0\calD$ is locally finite free over $\calO_{X_{\widehat \bfO_{K_\infty}}}$ and $\Fil^n\calD = t^n\Fil^0\calD$ for any $n\in \bZ$. Note that $\phi_{\bV}$ extends to an operator on $\rD_{\rm Sen}(\bV)[\frac1t]$ naturally. See also \cite[Def. 3.3]{Pet23}.
 \end{rmk}
 \begin{rmk}\label{rmk:mod t case-Sen}
     Suppose that $n = 1$ (and thus $\widehat \bfO_{K_\infty,1} = K_\infty$). Then we get an equivalence 
     \[\rD_{\rm Sen}:\Vect(X_v,\widehat \calO_X)\to \HIG^{\Gamma_K}(X_{\widehat \bfO_{K_\infty,1}})\]
     from the category of $v$-bundles on $X_v$ to the category of $\Gamma_K$-equivariant Higgs bundles on $X_{\widehat \bfO_{K_\infty,1}}$. In this case, the Sen operator 
     \[\phi_\bV:\rD_{\rm Sen}(\bV)\to \rD_{\rm Sen}(\bV)\]
     associated to $\bV\in \Vect(X_v,\widehat \calO_X)$ is $\calO_{X_{\widehat \bfO_{K_\infty,1}}}$-linear.
 \end{rmk}
  As in the classical case, for a $\bB_{\dR}^+$-local system (resp. $v$-bundle) $\bV$, being de Rham (resp. Hodge--Tate) is determined by the associated Sen operator $\phi_\bV$.
 \begin{lem}[\emph{\cite[Prop. 5.3]{Shi18}, \cite[Lem. 3.6]{Pet23}}]\label{lem: HT-dR via Sen}
     Keep notations as above.
     \begin{enumerate}
         \item Let $\bV\in \Vect(X_v,\bB_{\dR}^+)$ be a $\bB_{\dR}^+$-local system. Then $\bV$ is de Rham if and only if $(\rD_{\rm Sen}(\bV)[\frac{1}{t}])^{\phi_\bV = 0 }$ is a vector bundle of rank $\rk(\bV)$.  

         \item Let $\bV\in \Vect(X_v,\widehat \calO_X)$ be a $v$-bundle on $X_v$. Then the following statements are equivalent:
         
         \begin{enumerate}
             \item $\bV$ is Hodge--Tate.

             \item $\phi_{\bV}$ is semi-simple with eigenvalues in $\bZ$.

             \item The natural morphism 
             \[\rD_{\rm HT}(\bV)\otimes_{\calO_X}\calO\bB_{\rm HT}\to \bV\otimes_{\widehat \calO_X}\calO\bB_{\rm HT}\]
             is an isomorphism that is compatible with Higgs fields.
         \end{enumerate}
     \end{enumerate}
 \end{lem}
 \begin{proof}
     Since the problem is local on $X_\et$, we may assume that $X = \Spa(R,R^+)$ is affinoid.

     For Item (1): Note that $\nabla_{\rD_{\rm Sen}(\bV)}$ induces an integrable connection on $(\rD_{\rm Sen}(\bV)[\frac{1}{t}])^{\phi_\bV = 0}$ which forces that $(\rD_{\rm Sen}(\bV)[\frac{1}{t}])^{\phi_\bV = 0}$ is a locally finite free over $\calO_{X_{\widehat{\bfO}_{K_\infty,1}}}$. 
     By \cite[Prop. 13.1]{GMWdRrel}, the natural morphism
     \[\rD_{\dR}(\bV)\otimes_KK_\infty\to (\rD_{\rm Sen}(\bV)[\frac{1}{t}])^{\phi_\bV = 0}\]
     is an isomorphism. Then the result follows from the same proof of \cite[Lem. 3.6(1)]{Pet23}.

     For Item (2): After shrinking $X$ if necessary, we may assume that $\calM(\bV)(X)$ is finite free over $R_{K_\infty}$. By definition, 
     \[\rD_{\rH\rT}(\bV) = \oplus_{n\in \bZ}\big(\calM(\bV)(n)\big)^{\Gamma_K}.\]
     Note that the Sen operator associated to $\calM(\bV)(n)$ is $\phi_\bV+n$. By \cite[Prop. 13.1]{GMWdRrel}, the natural morphism
     \[\big(\calM(\bV)(n)\big)^{\Gamma_K}\otimes_KK_\infty\to\calM(\bV)^{\phi_\bV+n = 0}\]
     is an isomorphism, yielding that
     \[\rD_{\rH\rT}(\bV)\otimes_KK_\infty\to \oplus_{n\in\bZ}(\calM(\bV)^{\phi_\bV = n})\]
     is an isomorphism. Then the result follows from the same proof of \cite[Prop. 5.3 and Th. 5.5]{Shi18}
 \end{proof}

 \begin{cor}\label{cor:dR imply HT}
     Let $\bV\in \Vect(X_v,\bB_{\dR}^+)$ be a $\bB_{\dR}^+$-local system and $\overline \bV:=\bV/t\bV\in \Vect(X_v,\widehat \calO_X)$ be the induced $v$-bundle. If $\bV$ is de Rham, then $\overline \bV$ is Hodge--Tate.
 \end{cor}
 \begin{proof}
     Let $\calM(\bV)$ be the $G_K$-equivariant filtered integrable connection on $\calX$ associated to $\bV$ (cf. Remark \ref{rmk:torsionfree case}). By \cite[Cor. 3.12]{LZ17}, we have 
     \[\rD_{\dR}(\bV)\widehat \otimes_K\bB_{\dR}\cong \calM(\bV).\]
     By taking $\Gal(K/K_\infty)$-invariants and then (pro-)locally analytic vectors, we see that
     \[\rD_{\dR}(\bV)\widehat \otimes_K\widehat \bfO_{K_\infty}[\frac1t]\cong \rD_{\rm Sen}(\bV)[\frac1t].\]
     In particular, there exists some $n\gg 0$ such that 
     \[t^n\rD_{\dR}(\bV)\widehat \otimes_K\widehat \bfO_{K_\infty}\subset t\bV\subset \bV\subset t^{-n}\rD_{\dR}(\bV)\widehat \otimes_K\widehat \bfO_{K_\infty}.\]
     Thus, $\overline \bV$ is a sub-quotient of $t^{-n}\rD_{\dR}(\bV)\widehat \otimes_K\widehat \bfO_{K_\infty}/t^n\rD_{\dR}(\bV)\widehat \otimes_K\widehat \bfO_{K_\infty}$. 
     
     Regard $\phi_{\bV}$ as an $\calO_X$-linear morphism on $t^{-n}\rD_{\dR}(\bV)\widehat \otimes_K\widehat \bfO_{K_\infty}/t^n\rD_{\dR}(\bV)\widehat \otimes_K\widehat \bfO_{K_\infty}$ and then we have $P(\phi_{\bV}) = 0$ with $P(T) = \prod_{i=-n}^n(T-i)$ because $\rD_{\dR}(\bV)$ is killed by $\phi_\bV$. Note that the restriction of $\phi_{\bV}$ to $\overline \bV$ is exactly $\phi_{\overline \bV}$. One can conclude by Lemma \ref{lem: HT-dR via Sen}.
 \end{proof}

\section{Strongly Hodge--Tate $\bB_{\dR}^+$-local systems}\label{sec:sHT is dR-LZ}

  This section is devoted to showing our main result, which says strong Hodge-Tateness implies de Rhamness for $\bB_{\dR}^+$-local systems, following the strategy that we mentioned in \S\ref{ssec:intro-strategy}.
  Let $X$ be a quasi-compact smooth rigid variety of dimension $d$ over $K$ as before.

  \begin{defn}\label{dfn:lattice}
      Let $\bV\in \Vect(X_v,\bB_{\dR}^+)$ be a $\bB_{\dR}^+$-local system. By a lattice $\bW$ of $\bV[\frac1t]$, we mean a $\bB_{\dR}^+$-local system $\bW\subset \bV[\frac1t]$ such that $\bW[\frac1t] = \bV[\frac1t]$. If moreover, $\bW\subset \bV$, we say $\bW$ is a lattice of $\bV$.  \end{defn}

  \begin{defn}\label{dfn:sHT}
      Let $\bV\in \Vect(X_v,\bB_{\dR}^+)$ be a $\bB_{\dR}^+$-local system. We say $\bV$ is \emph{strongly Hodge--Tate}, if any lattice $\bW\subset \bV$ is Hodge--Tate.
  \end{defn}

 \begin{thm}\label{thm:sHT is dR-LZ}
      A $\bB_{\dR}^+$-local system $\bV$ is de Rham if and only if it is strongly Hodge--Tate.
  \end{thm}
  \begin{proof}
  The direction ``de Rham $\Rightarrow$ strongly Hodge--Tate'' follows by Corollary \ref{cor:dR imply HT}. The other implication with be handled with later. (See the paragraph above Remark \ref{rmk:sHT is local}.)
  \end{proof}
  
  Before proving the above theorem, we first make some preparations.
  \begin{construction}
      Let $\bV$ be a $\bB_{\dR}^+$-local system on $X_v$. For any integers $a\leq b$, define 
      \[\bV^{[a,b]}:=t^a\bV/t^{b+1}\bV\in \Vect(X_v,\bB_{\dR,b-a+1}^+).\]
      We also put
      \[\bV^{[-\infty,b]}:=\bV[\frac1t]/t^{b+1}\bV, \bV^{[a,+\infty]}:=t^a\bV \text{ and }\bV^{[-\infty.+\infty]}:=\bV[\frac1t].\]
      Similarly, for any $\Gamma_K$-equivariant connection $(\calD,\nabla)\in \MIC_t^{\Gamma_K}(X_{\widehat \bfO_{K_\infty}})$, one can define $(D^{[a,b]},\nabla)$ for any $-\infty\leq a\leq b\leq +\infty$ such that
      \[\rD_{\rm Sen}(\bV^{[a,b]}) = t^a\rD_{\rm Sen}(\bV)/t^{b+1}\rD_{\rm Sen}(\bV).\]
      Note that for any $a_2\leq a_1\leq b_1\leq b_2$ we have natural morphisms
      \[\bV^{[a_2,b_2]}\xleftarrow{\iota^{[a_2\leq a_1,b_2]}}\bV^{[a_1,b_2]}\xrightarrow{{\rm pr}^{[a_1,b_1\leq b_2]}}\bV^{[a_1,b_1]}\xrightarrow{\iota^{[a_2\leq a_1,b_1]}}\bV^{[a_2,b_1]}\xleftarrow{{\rm pr}^{[a_2,b_1\leq b_2]}}\bV^{[a_2,b_2]},\]
      where $\iota$-maps are the natural inclusions while $\rm pr$-maps are the natural quotients. By abuse of notation, we also denote $\rD_{\rm Sen}(\iota^{[a_2\leq a_1,b]})$ and $\rD_{\rm Sen}({\rm pr}^{[a,b_1\leq b_2]})$ by $\iota^{[a_2\leq a_1,b]}$ and ${\rm pr}^{[a,b_1\leq b_2]}$, respectively.
  \end{construction}
  \begin{lem}\label{lem:reduce to torsion}
      Let $\bV$ be a strongly Hodge--Tate $\bB_{\dR}^+$-local system of rank $r$ with Hodge--Tate weight $w_1\leq \cdots\leq w_r$. Then for any $a^\prime\leq a\leq -w_r\leq -w_1\leq b\leq b^\prime$, the natural morphisms
      \[\iota^{[a^\prime\leq a,b]}:\rD_{\rm Sen}(\bV^{[a,b]})^{\phi_{\bV} = 0}\to \rD_{\rm Sen}(\bV^{[a^\prime,b]})^{\phi_{\bV} = 0} \] and \[ {\rm pr}^{[a,b\leq b^\prime]}:\rD_{\rm Sen}(\bV^{[a,b^\prime]})^{\phi_{\bV} = 0}\to \rD_{\rm Sen}(\bV^{[a,b]})^{\phi_{\bV} = 0}\]
      are both isomorphisms.
  \end{lem}
  \begin{proof}
      Since for any $a$, we have
      \[\rD_{\rm Sen}(\bV^{[a,+\infty]})^{\phi_\bV = 0}= \varprojlim_{a^\prime>a}\rD_{\rm Sen}(\bV^{[a,a^\prime]})^{\phi_\bV = 0} \text{ and }\rD_{\rm Sen}(\bV^{[-\infty,a]})^{\phi_\bV = 0}= \colim_{a^\prime\leq a}\rD_{\rm Sen}(\bV^{[a^\prime,a]})^{\phi_\bV = 0},\]
      it suffices to deal with the case $a^{\prime} = a-1$ and $b^\prime = b+1$.

      Consider the short exact sequence
      \[0\to \bV^{[a,b]}\xrightarrow{\iota^{[a-1\leq a,b]}}\bV^{[a-1,b]}\to \bV^{[a-1,a-1]}\to 0,\]
      which induces the following commutative diagram with exact rows:
      \begin{equation*}
          \begin{tikzcd}
              0 \arrow[r] & {\rD_{\rm Sen}(\bV^{[a,b]})} \arrow[d, "\phi_{\bV}"] \arrow[r] & {\rD_{\rm Sen}(\bV^{[a-1,b]})} \arrow[d, "\phi_{\bV}"] \arrow[r] & {\rD_{\rm Sen}(\bV^{[a-1,a-1]})} \arrow[d, "\phi_{\bV}"] \arrow[r] & 0 \\
               0 \arrow[r] & {\rD_{\rm Sen}(\bV^{[a,b]})} \arrow[r]  & {\rD_{\rm Sen}(\bV^{[a-1,b]})} \arrow[r]  & {\rD_{\rm Sen}(\bV^{[a-1,a-1]})} \arrow[r]  & 0
          \end{tikzcd}
      \end{equation*}
      Since $\bV^{[a-1,a-1]}\in \Vect(X_v,\widehat \calO_X)$ is Hodge--Tate with Hodge--Tate weights $w_1+a-1\leq \cdots\leq w_r+a-1$ and $w_r+a-1\leq -1$ (because $a\leq -w_r$). By Lemma \ref{lem: HT-dR via Sen}(2), we have 
      \[{\rD_{\rm Sen}(\bV^{[a-1,a-1]})} = \oplus_{i=1}^r\rD_{\rm Sen}(\overline \bV)^{\phi_{\bV} = w_i+a-1},\]
      which implies that
      \[\phi_{\bV}:  {\rD_{\rm Sen}(\bV^{[a-1,a-1]})}\to  {\rD_{\rm Sen}(\bV^{[a-1,a-1]})}\]
      is an isomorphism. So we have
      \[\iota^{[a-1\leq a,b]}:\rD_{\rm Sen}(\bV^{[a,b]})^{\phi_\bV = 0} \to \rD_{\rm Sen}(\bV^{[a-1,b]})^{\phi_\bV = 0}\]
      is an isomorphism as well. 

      A similar argument shows that 
      \[{\rm pr}^{[a,b\leq b+1]}:\rD_{\rm Sen}(\bV^{[a,b+1]})^{\phi_\bV = 0} \to \rD_{\rm Sen}(\bV^{[a,b]})^{\phi_\bV = 0}\]
      is also an isomorphism. This completes the proof.
  \end{proof}
  
  \begin{cor}\label{cor:reduce to torsion}
      Let $\bV$ be a strongly Hodge--Tate $\bB_{\dR}^+$-local system with Hodge--Tate weights  contained in $[-n,n]$. Then there exists a natural isomorphism
      \[\rD_{\rm Sen}(\bV^{[-n,n]})^{\phi_{\bV} = 0}\cong \big(\rD_{\rm Sen}(\bV)[\frac{1}{t}]\big)^{\phi_{\bV}= 0}.\]
  \end{cor}
  \begin{proof}
      This is a special case of Lemma \ref{lem:reduce to torsion}.
  \end{proof}
  The following lemma tells us when a $\bB_{\dR}^+$-local system is strongly Hodge--Tate.
  \begin{lem}\label{lem:sHT via Sen operator}
      Let $\bV$ be a $\bB_{\dR}^+$-local system on $X_v$. Then it is strongly Hodge--Tate if and only if for any $n\geq 0$, the Sen operator $\phi_{\bV}$, viewed as an $\calO_X$-linear endomorphism on $\rD_{\rm Sen}(\bV^{[-n,n]})$, is semi-simple with eigenvalues in $\bZ$.
  \end{lem}
  \begin{proof}
      Note that for any lattice $\bW\subset \bV$, there exists some $n\gg 0$ such that
      \[t^n\bV\subset t\bW\subset \bW\subset t^{-n}\bV.\]
      Then $\overline \bW$ is a sub-quotient of $\bV^{[-n,n]}$ and thus $\rD_{\rm Sen}(\overline \bW)$ is a $\phi_{\bV}$-stable sub-quotient of $\rD_{\rm Sen}(\bV^{[-n,n]})$. So the ``if'' part follows from Lemma \ref{lem: HT-dR via Sen}(2) directly.

      It remains to show the ``only if'' part. Suppose that $\bV$ is strongly Hodge--Tate and put $\bV_n:=\bV^{[-n,n]}\in \Vect(X_v,\bB_{\dR,2n+1}^+)$ for short. We only need to show that the natural inclusion
      \begin{equation}\label{equ:sHT via Sen operator}
          \oplus_{a\in\bZ}\rD_{\rm Sen}(\bV_n)^{\phi_{\bV} = a}\to \rD_{\rm Sen}(\bV_n)
      \end{equation}
      is an isomorphism.
      Since $\bV$ is strongly Hodge--Tate, there exists some $N\gg 0$ such that the natural inclusion
      \[\oplus_{w\in\bZ}\rD_{\rm Sen}(\bV_n)^{(\phi_{\bV}-w)^N = 0}\to \rD_{\rm Sen}(\bV_n)\]
      is an isomorphism. 
      
      For any $a\in \bZ$, define
      \[\rD_{\rm Sen}(\bV_n)^{\geq a}:=\oplus_{w\geq a}\rD_{\rm Sen}(\bV_n)^{(\phi_{\bV}-w)^N = 0}.\]
      Since $\phi_\bV$ is $\Gamma_K$-equivariant, we see that $\bV_n^{\geq a}$ is $\Gamma_K$-stable. Recall that by \eqref{equ:phi commute with nabla}, we have $(\phi_{\bV}-1)\circ\nabla_{\rD_{\rm Sen}(\bV)} = \nabla_{\rD_{\rm Sen}(\bV)}\circ \phi_{\bV}$, which implies that for any $b\in\bZ$ and $m\geq 0$, we have 
      \[(\phi_{\bV}-(1+b))^m\circ\nabla_{\rD_{\rm Sen}(\bV)} = \nabla_{\rD_{\rm Sen}(\bV)}\circ (\phi_{\bV}-b)^m,\]
      yielding that $\bV_n^{\geq a}$ is stable under the action of $\nabla_{\rD_{\rm Sen}(\bV)}$. Denote by $D^{\geq a}\subset \rD_{\rm Sen}(\bV^{[-n,+\infty]}) = t^{-n}\rD_{\rm Sen}(\bV)$ the pre-image of $\rD_{\rm Sen}(\bV_n)^{\geq a}$ and then it is stable under the actions of $\nabla_{\rD_{\rm Sen}(\bV)}$ and $\Gamma_K$. 
      
      We claim that $D^{\geq a}$ is also a vector bundle on $X_{\widehat \bfO_{K_\infty}}$ of rank $r$. Since the problem is local on $X_{\et}$, we may assume that $X = \Spa(R,R^+)$ is affinoid such that $\rD_{\rm Sen}(\bV)$ is finite free over $\calO_{X_{\widehat \bfO_{K_\infty}}}$. By construction, viewed as  $\calO_{X_{\widehat \bfO_{K_\infty,1}}}$-modules, both $t^{-n}\rD_{\rm Sen}(\bV)/D^{\geq a}$ and $D^{\geq a}/t^{n+1}\rD_{\rm Sen}(\bV)$ are finite projective. Then the claim follows from Lemma \ref{lem:torsionfree projectivity}.

      As $\rD_{\rm Sen}:\Vect(X_v,\bB_{\dR}^+)\to \MIC_t^{\Gamma_K}(X_{\widehat \bfO_{K_\infty}})$ is an equivalence of categories, there exists a $\bB_{\dR}^+$-local system $t^{n+1}\bV\subset\bW\subset t^{-n}\bV$ such that $\rD_{\rm Sen}(\bW) = D^{\geq a}$. As a consequence, we see that
      \[\rD_{\rm Sen}(\bV_n)^{\geq a} = \rD_{\rm Sen}(\bW)/t^{n+1}\rD_{\rm Sen}(\bV).\]
      Note that the action of $\phi_{\bV}$ on $\rD_{\rm Sen}(\bV_n)^{\geq a}/t\rD_{\rm Sen}(\bV_n)^{\geq a}$ is always semi-simple with eigenvalues in $\bZ$ because $\overline \bW = \bW/t\bW$ is Hodge--Tate and $\rD_{\rm Sen}(\bV_n)^{\geq a}/t\rD_{\rm Sen}(\bV_n)^{\geq a}$ is a quotient of $\rD_{\rm Sen}(\bW)/t\rD_{\rm Sen}(\bW)$.  By the same argument in the proof of Proposition \ref{prop:eigen-decomposition for strongly HT}, we see that
      \[\rD_{\rm Sen}(\bV_n)^{\geq a} = \oplus_{w\geq a}\rD_{\rm Sen}(\bV_n)^{\phi_{\bV}=w}.\]
      Since $a$ is arbitrary, we see that \eqref{equ:sHT via Sen operator} is an isomorphism as desired.
  \end{proof}

  Now, we are able to prove Theorem \ref{thm:sHT is dR-LZ}.
  \begin{proof}[\textbf{Proof of Theorem \ref{thm:sHT is dR-LZ}}]
      By Lemma \ref{lem: HT-dR via Sen}(1) and Corollary \ref{cor:reduce to torsion}, it suffices to show that for some $n\gg 0$, $(\rD_{\rm Sen}(\bV)[\frac1t])^{\phi_\bV = 0}$ is a vector bundle of rank $r := \rk(\bV)$. 
      
      Since the problem is local on $X_\et$, we may assume that $X = \Spa(R,R^+)$ is affinoid and view $\rD_{\rm Sen}(\bV)$ as a finite projective $\widehat \bfO_{R_{K_\infty}}$-module of rank $r$. By Lemma \ref{lem:sHT via Sen operator} and Proposition \ref{prop:eigen-decomposition for strongly HT}, it is easy to see that $(\rD_{\rm Sen}(\bV),\phi_\bV)$ is an adaptable strongly Hodge--Tate regular connection over $\widehat \bfO_{R_{K_\infty}} = R_{K_\infty}[[t]]$ in the sense of Definition \ref{dfn:Hodge--Tate regular connection}. Then one can conclude by Corollary \ref{cor:full rank for sHT} by choosing $n\gg 0$ such that the Hodge--Tate weights of $\overline \bV(-n)$ are all negative and the Hodge--Tate weights of $\overline \bV(n)$ are all positive.
  \end{proof}

  \begin{rmk}\label{rmk:sHT is local}
      Let $\bV$ be a $\bB_{\dR}^+$-local system on $X_v$. It is easy to see that if there exists an \'etale covering $\{U_i = \Spa(R_i,R_i^+)\to X\}_{i\in I}$ of $X$ such that the restriction of $\bV_{\mid_{U_i}}$ is strongly Hodge--Tate for each $i$, then $\bV$ is strongly Hodge--Tate. But the converse statement is not very direct from the definition because $\bV_{\mid_{U_i}}$ may have lattices that are not of the form $\bW_{\mid_{U_i}}$ for some global lattice $\bW\subset\bV$. However, using Lemma \ref{lem:sHT via Sen operator}, we see that the converse statement is true: If $\bV$ is strongly Hodge--Tate, then for any $i$, $\bV_{\mid_{U_i}}$ must be strongly Hodge--Tate. This is quite surprising to us because we do not know how to prove this without using Lemma \ref{lem:sHT via Sen operator}.
  \end{rmk}
  \begin{rmk}
      Using Lemma \ref{lem:sHT via Sen operator}, one can give an easy proof for that being strongly Hodge--Tate implies being de Rham: Let $\bV$ be a strongly Hodge--Tate $\bB_{\dR}^+$-local system. Then for any classical point $x\in X$, $\bV_x$ defines a strongly Hodge--Tate $\bfB_{\dR}^+$-representation of $G_{\kappa(x)}$, where $\kappa(x)$ is the residue field at $x$ which is a finite extension of $K$. By Fontaine's result \cite[Prop. 3.21]{Fon04}, $\bV_x$ is de Rham. By the rigidity theorem of Liu--Zhu \cite{LZ17}, we see that $\bV$ is de Rham.
  \end{rmk}
  We end this section with the following result.
  \begin{prop}\label{prop:explicit DSen of sHT}
      Suppose that $X = \Spa(R,R^+)$ is affinoid and $\bV$ is a strongly Hodge--Tate $\bB_{\dR}^+$-local system of rank $r$. Then the underlying regular connection $(\rD_{\rm Sen}(\bV),\phi_\bV)$ is of the form
      \[\rD_{\rm Sen}(\bV) = \oplus_{i=1}^sQ_i\{n_i\} \text{(cf. Construction \ref{construction:obvious connection})},\]
      where $Q_j$ is finite projective over $\widehat \bfO_{R_{K_\infty}}$ of rank $r_i$ such that $\sum_{i=1}^sr_i = r$ and  $n_1< \cdots< n_s$ are uniquely determined such that the Hodge--Tate weight of $\bV$ is given by 
      \[w_1 = \cdots = w_{r_1} = n_1 \leq w_{r_1+1} = \cdots = w_{r_1+r_2} = n_2\leq  \cdots \leq w_{r_1+\cdots+r_{s-1}+1} = \cdots =w_{r_1+\cdots+r_s = r} = n_s.\]
  \end{prop}
  \begin{proof}
      This follows from Theorem \ref{thm:structure of sHT}.
  \end{proof}

\section{Appendix: Two definitions of de Rhamness}\label{sec:appendix}

  Let $X$ be a smooth rigid variety of dimension $d$ over $K$ as before. In this appendix, we compare two definitions of de Rhamness for $\bB_{\dR}^+$-local systems, using the period sheaves $\calO\bB_{\dR,{\rm LZ}}$ and $\calO\bB_{\dR,{\rm Sch}}$, respectively (cf. Definitions \ref{dfn:dR-LZ} and \ref{dfn:dR-Scholze}). We will show these two definitions are actually equivalent; see Theorem \ref{thm:sHT is dR}.

  \begin{defn}\label{dfn:dR-Scholze} 
      A $\bB_{\dR}^+$-local system $\bV$ is called \emph{$\calO\bB_{\dR,{\rm Sch}}$-admissible} if there exists a filtered integrable connection 
      \[(\calM,\nabla:\calM\to \calM\otimes_{\calO_X}\Omega^1_X)\]
      on $X_{\et}$ satisfying the Griffiths transversality such that there exists an isomorphism
      \[\bV\otimes_{\bB_\dR^+}\calO\bB_{\dR,{\rm Sch}}\cong \calM\otimes_{\calO_X}\calO\bB_{\dR,{\rm Sch}}\]
      which is compatible with filtrations and connections.
  \end{defn}
  \begin{thm}[\emph{\cite[Th. 7.6]{Sch13}}]\label{Thm:RH-Scholze}
      Let $X$ be a smooth rigid analytic variety over $K$ and $\nu:X_v\to X_\et$ be the natural morphism of sites. Then the functor
      \[\bV\mapsto (\calM(\bV):=\nu_*(\bV\otimes_{\bB_\dR^+}\calO\bB_{\dR,{\rm Sch}}),\nabla:=\nu_*(\id_{\bV}\otimes\rd),\{\Fil^n\calM(\bV):=\nu_*(\bV\otimes\Fil^n\calO\bB_{\dR,{\rm Sch}})\}_{n\in \bZ})\]
      induces an equivalence
      \[\Vect^{\dR}(X_v,\bB_{\dR}^+)\xrightarrow{\simeq}\MIC_{\Fil}(X_\et)\]
      from the category $\Vect^{\dR}(X_v,\bB_{\dR}^+)$ of $\calO\bB_{\dR,{\rm Sch}}$-admissible $\bB_{\dR}^+$-local systems on $X_v$ to the category $\MIC_{\Fil}(X_\et)$ of filtered integrable connections on $X_\et$ that is compatible with tensor products and duals. Its quasi-inverse is given by
      \[(\calM,\nabla)\mapsto \bV(\calM):=\Fil^0(\calM\otimes\calO\bB_{\dR,{\rm Sch}})^{\nabla = 0}.\]
  \end{thm}

  \begin{thm}\label{thm:sHT is dR}
      Let $\bV$ be a $\bB_{\dR}^+$-local system on $X_v$. Then it is $\calO\bB_{\dR,{\rm Sch}}$-admissible if and only if it is de Rham.
  \end{thm}
  \begin{proof}
      Let $\bV$ be a $\bB_{\dR}^+$-local system. Note that we have an injection 
      \[\bV\otimes_{\bB_{\dR}^+}\calO\bB_{\dR,{\rm Sch}}\to \bV\otimes_{\bB_{\dR}^+}\calO\bB_{\dR,{\rm LZ}},\]
      which yields an injection (as $\calO\bB_{\dR,{\rm Sch}}\subset \calO\bB_{\dR,{\rm LZ}}$)
      \[\iota_\bV:\rD_{\dR,{\rm Sch}}(\bV):=\nu_\ast(\bV\otimes_{\bB_{\dR}^+}\calO\bB_{\dR,{\rm Sch}})\to \rD_{\dR}(\bV)\]
      that is compatible with connections and filtrations, where $\nu:X_v\to X_\et$ is the natural morphism of sites.

      If $\bV$ is $\calO\bB_{\dR,{\rm Sch}}$-admissible, then $\rD_{\dR,{\rm Sch}}(\bV)$ a vector bundle of rank $\rk(\bV)$. Then so is $\rD_{\dR}(\bV)$, which means $\bV$ is de Rham.

      Now, we suppose that $\bV$ is de Rham (and thus strongly Hodge--Tate). Since $\iota_{\bV}$ is always injective, it suffices to show that it is also surjective. Since the problem is local on $X_{\et}$, we may assume that $X = \Spa(R,R^+)$ is affinoid and admits a toric chart with coordinates $T_1,\dots,T_d$.

      Replacing $\bV$ by $t^{-n}\bV$ for $n\gg 0$, we may assume that
      \[\rD_{\rm Sen}(\bV)^{\phi_{\bV} = 0} = (\rD_{\rm Sen}[\frac1t])^{\phi_\bV=0}.\]
      By taking \'etale localisation of $X$, we may assume that, in Proposition \ref{prop:explicit DSen of sHT}, the underlying regular connection $(\rD_{\rm Sen}(\bV),\phi_{\bV})$ is of the form
      \[\rD_{\rm Sen}(\bV) = \oplus_{i=1}^sQ_j\{n_j\}\]
      with $Q_i$ finite free over $\widehat \bfO_{R_{K_\infty}}$ of rank $r_i$ and $n_1< \cdots< n_s\leq 0$. Replacing $K$ by $K_n$ for $n\gg 0$, we may assume that for each $i$, $Q_i$ admits a basis $\underline e_i:= (e_{i,1},\dots,e_{i,r_i})$ such that for any $\delta\in \Gamma_K$,
      \[\delta(\underline e_i) = \chi^{n_i}(\delta)\underline e_i.\]
      As a consequence, we see that
      \[\rD_{\dR}(\bV) = \oplus_{i=1}^sR\cdot t^{-n_i}\underline e_i\]
      
      Now, we write 
      \[\nabla_{\rD_{\rm Sen}(\bV)} = \sum_{h=1}^r\nabla_h\otimes\frac{\rd\log T_h}{t}:\rD_{\rm Sen}(\bV)\to \oplus_{h=1}^r\rD_{\rm Sen}(\bV)\cdot\frac{\rd \log T_h}{t} = \rD_{\rm Sen}(\bV)(-1)\otimes_R\Omega^1_R.\]
      Note that $\nabla_{\rD_{\rm Sen}(\bV)}$ is $\Gamma_K$-equivariant; that is, for any $1\leq h\leq d$ and any $\delta\in\Gamma_K$,
      \[\delta\circ\nabla_h = \chi(\delta)\nabla_h\circ\delta.\]
      As a consequence, for any $1\leq i\leq s$, we have 
      \[\nabla_h(\underline e_i) = \underline e_1\cdot t^{n_i-n_1+1}A_{h,1i}+\underline e_2\cdot t^{n_i-n_2+1}A_{h,2i}+\cdots+\underline e_i\cdot tA_{h,ii}+\cdot \sum_{j\geq i+1}\underline e_j\cdot\delta_{n_j,n_i+1}A_{h,ji},\]
      where $A_{h,kl}\in \Mat_{r_k\times r_l}(R)$ and $\delta_{n_j,n_i+1}$ is the Kronecker's delta symbol; that it, $\delta_{n_j,n_i+1} = 1$ if $n_j = n_i+1$, and $\delta_{n_j,n_i+1} = 0$ if $n_j\neq n_i+1$. Denote by $A_h\in \Mat_r(\widehat \bfO_{R_{K_\infty}}[\frac{1}{t}])$ the matrix of $\frac{\nabla_h}{t}$ with respect to the basis $\underline e_1,\dots,\underline e_s$ of $\rD_{\rm Sen}(\bV)$. The above argument shows that \[A_h\in \Mat_r(\widehat \bfO_{R}[\frac{1}{t}])\cap \frac{\Mat_r(\widehat \bfO_R)}{t}\]
      is of the good shape in the sense of Definition \ref{dfn:good shape matrix} with respect to $\vec r = (r_1,\dots,r_s)$ and $\vec n = (n_1<\cdots<n_s)$.

      Keep notations as in Example \ref{exam:local description}. By \cite[Thm. 9.7(3)]{GMWdRrel}, the representation $\bV(X_\infty)$ of $\Gamma$ over $\bB_{\dR}^+(X_\infty)$ is of the form
      \[\begin{split}\bV(X_\infty) &= (\rD_{\rm Sen}(\bV)\otimes_{\widehat \bfO_{R_{K_\infty}}}\calO\bB_{\dR}^{[0,\infty]}(X_{\infty}))^{\nabla = 0} \\
      &= (\rD_{\rm Sen}(\bV)\otimes_{\widehat \bfO_{R_{K_\infty}}}\bB_{\dR}^+(X_{\infty})\langle W_1,\dots,W_d\rangle)^{\nabla = 0} \\
      &= \oplus_{i=1}^s\bB_{\dR}^+(X_\infty)\cdot \underline f_i,\end{split}\]
      where for any $1\leq i\leq s$, we have
      \[\underline f_i = \prod_{h=1}^d\gamma^{W_h}(\underline e_i) = \prod_{h=1}^d\exp(\nabla_hW_h)(\underline e_i).\]
      As a consequence, for any $1\leq h\leq d$ and any $\delta\in \Gamma_K$, we have
      \begin{equation*}
          \delta(\underline f_i) = \chi(\delta)^{n_i}\underline f_i \text { and }\gamma_h(\underline f_i) = \exp(t(A_h+\partial_{T_h}))\big(\underline f_i\big).
      \end{equation*}
      
      Note that
      \[\rD_{\dR,{\rm Sch}}(\bV) = \big((\bV\otimes_{\bB_{\dR}^+}\calO\bB_{\dR,{\rm Sch}})(X_\infty)\big)^{\Gamma} = \big(\oplus_{i=1}^s\bB_{\dR}^+(X_\infty)[[V_1,\dots,V_d]][\frac1t]\cdot \underline f_i\big)^{\Gamma}.\]
      To conclude, it suffices to show that 
      \[t^{-n_i}\underline e_i= t^{-n_i}\prod_{h=1}^d\exp(-\nabla_hW_h)(\underline f_i)\in \rD_{\dR,{\rm Sch}}(\bV) .\]
      As $A_h$ has good shape, by Lemma \ref{lem:good_shape_prod}, for any $n\geq 0$, $t^{r-1}(A_h+\partial_{T_h})^n(A_h)\in \Mat_r(\widehat \bfO_R)$ and thus we have
  \[\exp(-\nabla_hW_h)(\underline f_i) = \exp(-(A_h+\partial_{T_h})V_h)\big(\underline f_i\big) = \sum_{n\geq 0}(-1)^n(A_h+\partial_{T_h})^{n-1}(A_h)\frac{V_h^n}{n!}\big(\underline f_i\big)\in \oplus_{j=1}^s\calO\bB_{\dR,{\rm Sch}}(X_\infty)\cdot \underline f_j.\]
      In particular, we see that 
      \[t^{-n_i}\underline e_i = t^{-n_i}\prod_{h=1}^d\exp(-\nabla_hW_h)(\underline f_i)\in \rD_{\dR,{\rm Sch}}(\bV),\]
      yielding that $\iota_{\bV}$ is surjective and thus an isomorphism as desired.
  \end{proof}
\begin{defn}\label{dfn:good shape matrix}
     Given ranks $\vec r:=(r_1,\dots,r_s)$ with $r = r_1+\cdots+r_s$ and weights $\vec n = (n_1<\cdots<n_s)$, we say a blocked matrix $A = (A_{ij}\in \Mat_{r_i\times r_j}(\widehat \bfO_R)[\frac{1}{t}])_{1\leq i,j\leq s}\in \Mat_r(\widehat \bfO_R[\frac1t])$ has good shape with respect to $(\vec r,\vec n)$ if 
    \begin{itemize}
        \item (on the diagonal): for any $1\leq i\leq s$, we have $A_{ii}\in \Mat_{r_i}(\widehat \bfO_R)$;
        
        \item (below diagonal):  for any $j\geq i+1$, $A_{ji}\in \frac{1}{t^{j-i}}\Mat_{r_j\times r_i}(\widehat \bfO_R)$;

        \item (above diagonal): for any $j\leq i-1$, $A_{ji}\in t^{n_i-n_j}\Mat_{r_j\times r_i}(\widehat \bfO_R)$.
    \end{itemize}
    Note that if $A$ has good shape then $t^{s-1}A\in \Mat_r(\widehat \bfO_R)$ and thus $t^{r-1}A\in \Mat_r(\widehat \bfO_R)$.
\end{defn}

    \begin{lem} \label{lem:good_shape_prod}
        If $A$ and $B$ are both of good shape with respect to $(\vec r,\vec n)$, then so is $AB$.
    \end{lem}
    \begin{proof}
        Denote by $\nu$ the $t$-adic valuation.
        Put $AB =: C = (C_{ij}\in \Mat_{r_i\times r_j}(\widehat \bfO_R[\frac1t])$. Then $C_{ij} = \sum_{k=1}^sA_{ik}B_{kj}$.

        \begin{itemize}
            \item If $i\leq j\leq k$, we have
            \[\nu(A_{ik}B_{kj})\geq n_k-n_i+j-k = n_j-n_i+[(n_k-n_j)-(k-j)]\geq n_j-n_i.\]
            Here, we use the fact that $n_k-n_l\geq k-l$ for any $k\geq l$ because $n_k$'s are distinct integers.

            \item If $i\leq k\leq j$, we have
            \[\nu(A_{ik}B_{kj})\geq n_k-n_i+n_j-n_k = n_j-n_i.\]

            \item If $j\leq i\leq k$, we have
            \[\nu(A_{ik}B_{kj})\geq n_k-n_i+j-k = j-i+[(n_k-n_i)-(k-i)]\geq j-i.\]

            \item If $j\leq k\leq i$, we have
            \[\nu(A_{ik}B_{kj})\geq k-i+j-k = j-i.\]

            \item If $k\leq i\leq j$, we have
            \[\nu(A_{ik}B_{kj})\geq k-i+n_j-n_k = n_j-n_i+[(n_i-n_k)-(i-k)]\geq n_j-n_i.\]

            \item If $k\leq j\leq i$, we have
            \[\nu(A_{ik}B_{kj})\geq k-i+n_j-n_k = j-i+[(n_j-n_k)-(j-k)]\geq j-i.\]
        \end{itemize}
    This completes the proof.
    \end{proof}

\end{document}